\documentclass[11pt,a4paper]{article}

\usepackage[utf8]{inputenc}
\usepackage[T1]{fontenc}
\usepackage{textcomp}

\usepackage{amsmath}
\usepackage{amssymb}
\usepackage{amsfonts}

\usepackage[margin=2.5cm]{geometry}

\newcommand{\RR}{\mathbb{R}}
\newcommand{\NN}{\mathbb{N}}
\newcommand{\CC}{\mathbb{C}}
\newcommand{\QQ}{\mathbb{Q}}
\newcommand{\TT}{\mathbb{T}}
\newcommand{\DD}{\mathbb{D}}
\newcommand{\ZZ}{\mathbb{Z}}
\newcommand{\PP}{\mathbb{P}}
\newcommand{\BB}{\mathbb{B}}

\newcommand{\goth}{\mathfrak}

\newcommand{\bull}{\ensuremath{\blacksquare}}

\newcommand{\espace}{\ }

\providecommand{\centerline}[1]{\begin{center}#1\end{center}}

\begin{document}

\leftskip = 0pt
\rightskip = 0pt
  \title{\rm Dilated function systems: history, status report, and 
completeness via free polynomials} 
  \author{\rm Nikolai Nikolski} 
  \date{}
\maketitle 
\ \par 
\ \par 
  { \hfill \sl To Nik G Makarov, with admiration}\par 
  { \hfill  \sl and vivid memories of our joint years at Fontanka 27}\par 
\begin{abstract}
\espace \espace \espace \sl Section 1 of the paper contains a short 
survey on the Dilation Completeness Problem (DCP) and the links of 
dilated functions $ f(nx)$ to harmonic analysis on the tori $ \TT ^{n}$ 
and $ \TT ^{\infty }$, to the Riemann Hypothesis (RH), and some other 
problems. The main technical tools to treat the DCP are the Fourier-Bohr 
transform $ f\longmapsto \espace Bf$ on the discrete group of positive 
rationals $ \QQ _{+}$, as well as the weighted Hardy-type spaces on 
the corresponding (infinite dimensional) Reinhardt subdomains of $ {\Bbb D}^{\infty 
}$, including the polydiscs $ {\Bbb D}^{N}$ and the $ l^{p}$-unit balls 
$ {\Bbb B}_{p}^{N}$.\\
\espace \espace \espace \sl Some other geometric properties of dilated 
systems are also considered: minimality, uniform minimality, and basis 
properties.\\
\espace \espace \espace \sl Section 2 of the paper introduces the notions 
of "free polynomials" and "free Fourier spectra" in several variables 
and shows how they can be used for the DCP within Banach lattices. 
In particular, it is shown that for functions $ f$ whose Bohr transform 
$ Bf$ is factorable into free polynomials, the Beurling necessary condition 
is also sufficient for completeness.\\
\espace \espace \espace \sl Section 2 benefited from extensive discussions 
with Evgeny Abakumov (Universit\'e Gustave Eiffel, Paris), and its 
further developments are contained in our joint paper 
[AbN].
\end{abstract}

\ \par 
  \centerline{ \bf Contents}
\ \par 
\bf Section 1. What the DCP is about: a short survey.\ \par 
\espace \it 1.1. Basic $ L^{2}$ definitions.\ \par 
\espace 1.2. The Fourier-Bohr transform.\ \par 
\espace 1.4. Cyclicity in $ H^{2}(\DD ^{N})$.\ \par 
\espace 1.5. Several equivalent forms of the $ L^{2}$ DCP.\ \par 
\espace 1.6. The language of the invariant sequence lattices (ISL).\ \par 
\espace 1.7. Geometric properties of dilated systems.\ \par 
\espace 1.8. Short historical comments on dilated systems.\ \par 
\espace 1.9. Further references (five particular open questions in 1.9(B)).\ \par 
\espace 1.10. Allusions to the RH.\ \par 
\ \par 
\bf Section 2. Free polynomials: the case where the Beurling-type necessary 
condition is also sufficient.\ \par 
\espace \it 2.1. Free polynomials and Factorable functions in Hardy-Bergman-type 
spaces in polydiscs\bf .\ \par 
\espace \it 2.2. Examples: Free circulant Fourier spectra.\ \par 
\ \par 
\bf References\ \par 
\ \par 
  \centerline{ Section 1. What the DCP is about: a short survey.}
\ \par 
  \centerline{ \bf 1.1 Basic $ L^{2}$ definitions.}
\ \par 
\bf 1.1(A) General DCP and Periodic DCP: \rm Initially, the Dilation 
Completeness Problem consists in searching for functions $ f\in L^{p}_{loc}[0,\infty 
)$ such that\ \par 
\ \par 
  \centerline{ $ E_{f}=:\espace span_{L^{p}  (0,1)}\Big (f(nx)\Big \vert (0,1):\espace 
n=1,2,3,...\Big )=\espace L^{p}(0,1)$\it ,}
\ \par 
\rm where $ span_{X}(A)$ stands for the closed linear hull of $ A$. 
The famous Riemann Hypothesis (RH) on zeros of the $ \zeta$-function 
is closely related to the DCP for $ p=2$ and $ f(x)=$ $ {\frac{1}{x}} 
-[{\frac{1}{x}} ]$, $ x>0$:\ \par 
\espace \it (RH) is equivalent to the inclusion $ 1\in E_{f}$ \rm ([Bae2003]), 
\it and/or to the equality $ span_{L^{2}  (0,1)}\Big (f(sx)\Big \vert (0,1):$ 
$ s\geq 1\Big )=$ $ L^{2}(0,1)$ \rm ([Nym1950]).\ \par 
\espace \espace Recall that (RH) claims the property\ \par 
\ \par 
  \centerline{ $ Z(\zeta(\cdot ))=\espace \emptyset$, where $ \zeta(s)=\espace 
\displaystyle \sum _{k\geq 1}{\frac{\displaystyle 1}{\displaystyle k^{s}}} 
$,}
\ \par 
\rm for $ Re(s)>1$ (with the further extension of $ \zeta(\cdot )$ 
as a meromorphic function on $ \CC $); $ Z(F)$ denotes the zero set 
$ \{s:\espace 1/2<\espace Re(s)<\espace 1,\espace F(s)=\espace 0\}$.\ \par 
\espace \it S\rm ee about that also [Bal2002], Chapter 6 of [Nik2019], 
and a discussion in Sect.1.10 below.\ \par 
\ \par 
\espace \espace \espace \espace According to A.Wintner [Win1944], A.Beurling 
[Beu1945], and N.Romanov [Rom1946], the following partial case of the 
DCP (the periodic one) is also closely related to several number theoretic 
questions (in Diophantine analysis):\ \par 
\ \par 
\espace \it to determine $ 2$-periodic odd functions $ f$ on $ \RR $ 
such that $ f\in L^{2}(0,1)$ and $ E_{f}=\espace L^{2}(0,1)$\rm .\ \par 
\ \par 
\espace \espace In what follows we refer to this problem as \it the 
(periodic) DCP in $ L^{2}$ \rm and to the above class of functions 
$ f$ as $ L^{2}_{odd}(-1,1)$ endowed with the norm $ \Vert f\Vert ^{2}=\espace 
\int _{0}^{1}\vert f\vert ^{2}dx$. It is clear that the (integer) dilations\ \par 
\ \par 
  \centerline{ $ D_{n}:f(x)\longmapsto f(nx)$}
\ \par 
\rm form \it a multiplicative semigroup \rm of isometries on $ L^{2}_{odd}(-1,1)$:\ \par 
\ \par 
  \centerline{ $ D_{n}D_{m}=\espace D_{nm}$ for $ n,m\in \NN $. }
\ \par 
\rm (\it In contrast with $ f(x)\longmapsto f(nx)\Big \vert (0,1)$, 
$ f\in L^{2}(\RR _{+})$ related to the RH\rm ). The functions\ \par 
  \centerline{ $ e_{k}(x)=$ $ \sqrt{2} Sin(\pi kx)$, $ k=$ $ 1,2,...$}
\ \par 
\espace \rm form an orthonormal basis in $ L^{2}_{odd}(-1,1)$ and the 
dilations $ D_{n}$ act as\ \par 
\ \par 
  \centerline{ $ D_{n}:e_{k\espace }\longmapsto $ $ e_{nk}$ ($ n,k=$ 
$ 1,2,...$).}
\ \par 
\bf 1.1(B) Dilations on a sequence space: \rm Using the Parseval unitary 
equivalence between $ L^{2}_{odd}(-1,1)$ and the sequence space $ l^{2}(\NN 
),$ $ f\longmapsto \espace (\hat f(k))_{k\geq 1}$, $ \hat f(k)=\espace (f,e_{k})$, 
we transfer the dilations $ D_{n}$ into the dilations (we keep the 
same notation $ D$ for all dilations hoping that this will not lead 
to confusion)\ \par 
\ \par 
  \centerline{ $ D_{n}:l^{2}(\NN )\espace \rightarrow \espace l^{2}(\NN 
)$}
\ \par 
  \centerline{ $ D_{n}x=\espace D_{n}(x_{k})_{k\geq 1}=\espace D_{n}(\sum 
_{k\geq 1}x_{k}\delta _{k})=:\espace \sum _{k\geq 1}x_{k}\delta _{nk}$\rm , 
$ x\in l^{2}(\NN )$,}
\ \par 
\rm where $ \delta _{k}=\espace (\delta _{k,j})_{j\geq 1}$ stands for 
the standard $ 0-1$ orthobasis in $ l^{2}(\NN )$. In particular,\ \par 
\ \par 
  \centerline{ $ D_{n}\delta _{k}=$ $ \delta _{nk}$, $ \forall n,k\in 
\NN $,}
\ \par 
\rm and so $ (D_{n}x)_{j}=$ $ x_{n/j}$ if $ j\vert n$, and $ (D_{n}x)_{j}=0$ 
otherwise.\ \par 
\ \par 
\bf 1.1(C) The DCP for the $ H_{0}^{2}(\DD )$ composition semigroup. 
\rm More equivalent forms of the (periodic) DCP can be obtained by 
replacing the bases $ (e_{k})$ or $ (\delta _{k})$ in the above equations 
for the ONBs in other Hilbert spaces $ H$. For instance, for \it the 
Hardy space $ H=\espace H_{0}^{2}(\DD )$ \rm and $ e_{k}=\espace z^{k}$, 
$ k=1,2,...\espace $($ z$ being the identity map on $ \DD $, "the independent 
variable"). In this case the DCP concerns the cyclicity property of 
$ D_{n}f=\espace f\circ z^{n}$, $ f\in H^{2}_{0}(\DD )$: to describe 
$ f\in H_{0}^{2}(\DD )$ for which\ \par 
\ \par 
  \centerline{ $ H_{0}^{2}(\DD )=\espace span_{H^{2}}\Big (f(z^{n}):\espace 
n\geq 1\Big )$.}
\ \par 
  \centerline{ \bf 1.2. The Fourier-Bohr transform.}
\ \par 
\espace \espace \rm Here, we introduce the most powerful, transparent 
and convenient language perfectly adapted to treat the DCP and other 
properties of dilated systems.\ \par 
\ \par 
\bf 1.2(A) An additive writing of the multiplicative semigroup $ \NN $. 
\rm Since the additive (semi)groups are better involved in classical 
harmonic analysis, it is natural to replace multiplicative semigroup 
$ \NN $ with \it its isomorphic additive companion $ \ZZ _{+}(\infty )$ 
\rm using the Euclid canonical prime factorization:\ \par 
\espace \espace \espace $ {\Bbb Z}_{+}(\infty )$ \it consists of all 
sequences (multiindices) $ \alpha =\espace (\alpha _{j})_{j\geq 1}$, 
$ \alpha _{j}\in {\Bbb Z}_{+}$ such that $ supp(\alpha )=\espace \{j\in 
{\Bbb N}:\espace \alpha _{j}\not= \espace 0\}$ is finite.\ \par 
\espace \espace \espace \rm The semigroup isomorphism $ \NN \espace \leftarrow 
\rightarrow \espace {\Bbb Z}_{+}(\infty )$ is given by the Euclid prime 
decomposition:\ \par 
\ \par 
  \centerline{ $ n\longmapsto \espace \alpha (n)$ ($ n\in $$\NN $), 
where $ n=\espace n(\alpha )=\espace p^{\alpha (n)}:=\espace \prod p_{j}^{\alpha 
_{j}}$,}
\ \par 
$ p=\espace (p_{1},p_{2},...)$ \rm stands for the sequence of the consecutive 
primes ($ p_{1}=\espace 2$, $ p_{2}=\espace 3$, etc.) and $ \alpha (n)=\espace 
(\alpha _{1},\alpha _{2},...)$, $ \alpha _{j}\in {\Bbb Z}_{+}$.\ \par 
\espace \espace \espace Observe that the above change of variables 
$ n\longmapsto $ $ \alpha (n)$ unitarily transforms $ l^{2}(\NN )$ 
onto $ l^{2}({\Bbb Z}_{+}(\infty ))$, with the notation $ (x_{k})_{k\geq 
1\espace }\longmapsto \espace (x_{\alpha })_{\alpha \in \ZZ _{+}  (\infty 
)}$, $ \alpha =\espace \alpha (k)$, and the dilations $ D_{n}$ on $ 
l^{2}(\NN )$ into \it the right shift operators\ \par 
\ \par 
  \centerline{ $ S_{\alpha }$$_{\rm (n)}$\rm :$ l^{2}({\Bbb Z}_{+}(\infty 
))\espace \longrightarrow \espace l^{2}({\Bbb Z}_{+}(\infty ))$ where 
$ S_{\alpha }(x_{\beta })=\espace (x_{\beta -\alpha })_{\beta \in \ZZ 
_{+}  (\infty )}$, }
\ \par 
\rm with the usual convention $ x_{\beta -\alpha }=\espace 0$ if $ \beta 
-\alpha \not\in \ZZ _{+}(\infty )$.\ \par 
\ \par 
\bf 1.2(B) The Fourier transform on $ \QQ _{+}$, and its complex domain 
extension. \rm The last step in these unitary equivalencies is to apply 
the Fourier transform on $ {\Bbb Z}_{+}(\infty )\espace \subset \espace {\Bbb Z}(\infty 
)$ in its group duality between $ {\Bbb Z}(\infty )$ and $ \TT ^{\infty }$: 
multiplicative characters on $ \alpha \in {\Bbb Z}(\infty )$ are given 
by\ \par 
\ \par 
  \centerline{ $ \alpha =(\alpha _{k})_{k\geq 1\espace }\longmapsto \espace 
\xi ^{\alpha \espace }=:\espace \xi _{1}^{\alpha _{1}}...\xi _{k}^{\alpha _{k}}...\espace 
(finite\espace product),$}
\ \par 
\rm where $ \xi =$ $ (\xi _{k})_{k\geq 1}\in \TT ^{\infty }$ and $ {\Bbb Z}(\infty 
)$ stands for the discrete additive group of integer valued sequences 
with finite support, $ \TT ^{\infty }=\espace \{\xi =\espace (\xi _{k})_{k\geq 
1}:\espace \vert \xi _{k}\vert =\espace 1,\espace \forall k\}$ (endowed 
with the normalized Lebesgue measure $ m_{\infty }$ and the product 
topology). The Fourier transform (Fourier series) restricted to $ l^{2}({\Bbb Z}_{+}(\infty 
))$ is given by\ \par 
\ \par 
  \centerline{ $ {\cal F}x=$ $ \displaystyle \sum _{\alpha \in \ZZ _{+}  (\infty 
)}x_{\alpha }\xi ^{\alpha }$ $ (norm$ $ convergent$ $ orthogonal$ $ 
series$ $ in$ $ L^{2}(\TT ^{\infty }))$.}
\ \par 
\espace \espace \it The Hardy space $ H^{2}(\DD ^{\infty }_{2})$ on 
the Hilbert multidisc $ \DD ^{\infty }_{2}$ \rm (see Sect. 1.6 below 
for details),\ \par 
\ \par 
  \centerline{ $ \DD ^{\infty }_{2}=:\espace \{\lambda =\espace (\lambda _{j})_{j\geq 
1}:\espace \vert \lambda _{j}\vert <\espace 1\espace (\forall j),\espace \sum 
_{j}\vert \lambda _{j}\vert ^{2}<\espace \infty \}$}
\ \par 
\it is defined \rm as the space of (absolutely convergent) power series\ \par 
\ \par 
  \centerline{ $ F(\lambda )=\espace \sum _{\alpha \in \ZZ _{+}  (\infty 
)}x_{\alpha }\lambda ^{\alpha }$, $ \lambda ^{\alpha }=\espace \lambda _{1}^{\alpha 
_{1}}\lambda _{2}^{\alpha _{2}}...\lambda _{s}^{\alpha _{s}}...\espace (\lambda 
\in \DD ^{\infty }_{2})$}
\ \par 
\rm equipped with the corresponding $ l^{2}$ norm, $ \Vert F\Vert ^{2}=\espace 
\sum _{\alpha }\vert x_{\alpha }\vert ^{2}$.\ \par 
\espace \espace \espace The following \it Fourier-Bohr transform in 
complex domain \rm was introduced in [Boh1913] for the needs of the 
Dirichlet series theory (without speaking on Fourier)\ \par 
\ \par 
  \centerline{ $ B:l^{2}(\NN )\longrightarrow \espace H^{2}(\DD ^{\infty }_{2})$ 
or $ B:l^{2}({\Bbb Z}_{+}(\infty ))\longrightarrow \espace H^{2}(\DD ^{\infty 
}_{2})$,}
\ \par 
\rm being defined as\ \par 
  \centerline{ $ Bx(\lambda )=$ $ \sum _{k\in \NN }x_{k}\lambda ^{\alpha (k)}$, 
for $ x\in l^{2}(\NN )$ and $ \lambda \in \DD ^{\infty }_{2}$,}
\rm or as\ \par 
  \centerline{ $ Bx(\lambda )=$ $ \sum _{\alpha \in \ZZ _{+}  (\infty )}x_{\alpha 
}\lambda ^{\alpha }$, for $ x\in l^{2}({\Bbb Z}_{+}(\infty ))$ and 
$ \lambda \in \DD ^{\infty }_{2}$,}
\ \par 
\rm (we keep the same letter $ B$ for both).\ \par 
\espace \espace It is clear that $ B$ is unitary. It transforms the 
dilations $ D_{n}$ and the shifts $ S_{\alpha }$ into the multiplication 
operators on $ H^{2}(\DD ^{\infty }_{2})$ by the corresponding monomials\ \par 
\ \par 
  \centerline{ $ M_{\zeta^{\alpha }}F(\lambda )=\espace \lambda ^{\alpha }F(\lambda 
),\espace F\in H^{2}(\DD ^{\infty }_{2})$:}
\ \par 
  \centerline{ $ BD_{n}=\espace M_{\zeta^{\alpha }}B$\rm , $ BS_{\alpha }=$ 
$ M_{\zeta^{\alpha }}B$, where $ \alpha =\espace \alpha (n)\in {\Bbb Z}_{+}(\infty 
)$.}
\ \par 
\bf Remark. \rm As in the $ 1$-variable case, $ {\cal F}l^{2}({\Bbb Z}_{+}(\infty 
))=\espace H^{2}(\TT ^{\infty })$ is, in a sense, the boundary space 
for $ H^{2}(\DD ^{\infty }_{2})$ but we do not discuss or use here 
these links. However, \it and without any "boundary limits", we can 
isometrically identify $ {\cal F}f$ on $ \TT ^{\infty }$ and $ Bf$ 
on $ \DD ^{\infty }_{2}$, \rm as well as the products $ p(\xi ){\cal F}f(\xi 
)$ and $ p(\lambda )Bf(\lambda )$, and finally, the closed linear hulls 
$ span_{L^{2}  (\TT ^{\infty }  )}(p{\cal F}f:\espace p\in {\PP}(\CC ^{\infty 
}))$ and $ span_{H^{2}  (\DD _{2}^{\infty }  )}(pBf:$ $ p\in {\PP}(\CC 
^{\infty }))$.\ \par 
\espace \espace For simplifying the expressions, we are also speaking 
on Fourier-Bohr transforms $ Bf$ of functions $ f\in L^{2}_{odd}(-1,1)$ 
applying the above definitions to Fourier coefficients: $ Bf=\espace B(\hat 
f(k))_{k\geq 1}$. Below, the same convention applies to Banach lattices 
$ X=\espace X(\NN )$ or $ X=\espace X(\ZZ _{+}(\infty ))$ (see Sect. 
1.6).\ \par 
\ \par 
\bf 1.2(C) The Dirichlet series form of the Fourier-Bohr transform. 
\rm For $ x\in l^{2}({\Bbb N})$, the Parseval theorem says that\ \par 
\ \par 
  \centerline{ $ \Big \Vert x\Big \Vert ^{2}_{l^{2}  ({\Bbb N})}=\espace \displaystyle \int 
_{{\Bbb T}^{\infty }}\Big \vert Bx(\zeta)\Big \vert ^{2}dm_{\infty }(\zeta)$, 
$ \forall x\in l^{2}({\Bbb N})$.}
\ \par 
\rm Moreover, at least for functions $ F$ continuous on $ {\Bbb T}^{\infty 
}$ (for instance, for $ F=\espace Bx$, $ x\in l^{1}({\Bbb N})$), the 
following \it Bohr's formula \rm holds\ \par 
\ \par 
  \centerline{ $ \displaystyle \int _{{\Bbb T}^{\infty }}F(\zeta)dm_{\infty 
}(\zeta)=\espace lim_{T\longrightarrow \infty }{\frac{\displaystyle 1}{\displaystyle 
2T}} \displaystyle \int _{-T}^{T}F(K^{t})dt$,}
\ \par 
\rm where $ t\longmapsto K^{t}:=\espace (K_{1}^{-it},K_{2}^{-it},...)\in 
{\Bbb T}^{\infty }$, $ t\in {\Bbb R}$, stands for an arbitrary \it Kronecker 
solenoid \rm on $ {\Bbb T}^{\infty }$; the latter means the following 
property: numbers $ K_{j}$ are real and positive, and $ logK_{j},\espace j=\espace 
1,2,...$ are \it rationally independent \rm (which implies that the 
trajectory $ K^{t}:=$ $ (K_{1}^{-it},K_{2}^{-it},...)$, $ t\in {\Bbb R}$ 
is everywhere dense on $ {\Bbb T}^{\infty }$ for its compact topology).\ \par 
\espace \espace \espace In particular, for $ K_{j}=\espace p_{j}$ (consecutive 
primes) and for $ x\in l^{2}({\Bbb N})$, we deal with \it Dirichlet 
series \rm of the Hardy class $ H^{2}$,\ \par 
\ \par 
  \centerline{ $ Bx(K^{t})=\espace \displaystyle \sum _{n\in {\Bbb N}}{\frac{\displaystyle 
x_{n}}{\displaystyle n^{it}}} $; $ t\in {\Bbb R}$.}
\ \par 
\espace \rm Multiplication in $ BX(\NN )$ (in particular, multiplication 
of Dirichlet series) corresponds to the so called \it "Dirichlet convolution" 
\rm in $ X({\Bbb N})=\espace l^{2}(\NN )$. The choice $ x_{n}=\espace n^{-\gamma 
}$, $ \gamma >\espace 1/2$ (a completely multiplicative sequence!), 
gives \it the Riemann $ \zeta$-function \rm on a vertical line, $ Bx(K^{t})=$ 
$ \displaystyle \sum _{n\in {\Bbb N}}{\frac{\displaystyle 1}{\displaystyle n^{\gamma 
+it}}} $, $ t\in {\Bbb R}$.\ \par 
\ \par 
\bf 1.2(D) Conclusion: \rm The dilation cyclicity of a function $ f\in 
L^{2}_{odd}(-1,1)$ is equivalent to the dilation cyclicity in $ l^{2}(\NN 
)$ of the sequence of its Fourier coefficients $ (\hat f(k))_{k\geq 1}$, 
and to the $ M_{\zeta^{\alpha }}$-cyclicity in $ H^{2}(\DD ^{\infty }_{2})$ 
for its Bohr transform $ Bf$:\ \par 
\ \par 
  \centerline{ $ H^{2}(\DD ^{\infty }_{2})=\espace E_{Bf}=:\espace span_{H^{2}}(M_{\zeta^{\alpha 
}}Bf:\espace \alpha \in {\Bbb Z}_{+}(\infty ))=\espace clos_{H^{2}}(pBf:\espace 
p\in {\PP})$,}
\ \par 
\rm where $ {\PP}$ stands for the set of all polynomials in $ \DD ^{\infty 
}_{2}$.\ \par 
\ \par 
\bf 1.3. Beurling's Lemma ([Beu1945]). \it If $ f\in L^{2}_{odd}(-1,1)$ 
is dilation cyclic then\ \par 
\ \par 
  \centerline{ $ Bf(\lambda )\not= \espace 0,\espace \forall \lambda \in 
\DD ^{\infty }_{2}$\rm .}
\ \par 
\bf Proof. \rm The functional $ F\longmapsto \espace F(\lambda ),\espace F\in 
H^{2}(\DD ^{\infty }_{2})$ is bounded on $ H^{2}(\DD ^{\infty }_{2})$ 
(see Sect. 1.6(B) below), so if $ Bf(\lambda )=\espace 0$ for some 
$ \lambda $, the constant function $ F=\espace 1\espace $(for which 
$ (B1)(\lambda )=\espace 1$) cannot belong to $ BE_{f}$. $\bull $\ \par 
\ \par 
  \centerline{ \bf 1.4. Cyclicity in $ H^{2}(\DD ^{N})$.}
\ \par 
\espace \espace \rm The cyclicity question in $ H^{2}(\DD ^{\infty }_{2})$ 
contains the cyclicities in any classical Hardy space $ H^{2}(\DD ^{N})$ 
in the polydiscs $ \DD ^{N}$, $ N\in \NN $ as partial cases (when the 
given function $ F\in H^{2}(\DD ^{\infty }_{2})$ depends on (any) $ 
N$ variables $ \zeta_{k}$ only). Below we list a few basic facts on 
the cyclicity problem in $ H^{2}(\DD ^{N})$, i.e. the problem to describe 
$ F\in H^{2}(\DD ^{N})$ such that\ \par 
\ \par 
  \centerline{ $ H^{2}(\DD ^{N})=\espace E_{F}=:\espace span_{H^{2}  (\DD 
^{N}  )}(M_{\zeta^{\alpha }}F:$ $ \alpha \in {\Bbb Z}_{+}^{N})=$ $ clos_{H^{2}}(pF:$ 
$ p\in {\PP}(\CC ^{N}))$.}
\ \par 
\espace \rm Later on, we consider the same problem also for weighted 
spaces $ Bl^{p}(\ZZ _{+}^{N},w_{\alpha })$ and more general Banach 
lattices where the cyclicity of generic functions is still little known. 
This is why, certain particular classes of functions, as polynomials, 
attract a lot of attention.\ \par 
\espace \ \par 
\bf 1.4(A). The case of the unit disc $ \DD $, N=1. \rm This is the 
most classical case completely settled by V.I.Smirnov [Smi1928], [Smi1932] 
Sect.10 (using some G.Szeg\"o results, [Sze1920/1921]).\ \par 
\ \par 
\bf Theorem (V.Smirnov, 1928). \it A function $ F\in H^{2}(\DD )$ is 
cyclic if and only if it is "outer", i.e.\ \par 
\ \par 
  \centerline{ $ log\Big \vert F(0)\Big \vert =\espace \displaystyle \int _{\TT 
}log\Big \vert F\Big \vert dm$\rm .}
\ \par 
\espace \espace \rm The terms "outer/inner" were introduced much later 
by A.Beurling [Beu1949] (who rediscovered Theorem 1.4(A)); Smirnov 
and Szeg\"o spoke of "maximal functions" instead of "outer". The "if" 
part is proved in [Smi1928] relying on the Szeg\"o distance formula, 
[Sze1920/1921] (in [Smi1932] Sect.10 yet another independent proof 
is presented), and the "only if" part is obvious from the canonical 
inner-outer factorization established in the same paper [Smi1928]. 
We refer also to [NKh1988], [Nik2023] for several comments about this 
story.\ \par 
\ \par 
\bf 1.4(B). Polynomials in $ \CC $. \rm As a rare general fact and 
a precursor of our below treatment of Banach lattices (see Sections 
1.6 and 2), we show the following cyclicity criterion for the spaces 
of polynomials $ X=\espace ({\PP}(\CC ),\Vert \cdot \Vert )$ in one 
complex variable endowed \it with an arbitrary norm $ \Vert \cdot \Vert 
$ \rm such that the "shift mapping" $ f\longmapsto \espace zf$ is bounded 
on $ X$. We denote $ \overline{X}$ the completion of $ X$ with respect 
to $ \Vert \cdot \Vert $.\ \par 
\ \par 
\bf 1.4(C). Proposition. \it In the above notation, let\ \par 
\ \par 
  \centerline{ $ \Omega _{X}=\espace \{\lambda \in \CC :\espace \varphi _{\lambda 
}:p\longmapsto \espace p(\lambda )\espace is\espace bounded\espace on\espace 
X=\espace ({\PP}(\CC ),\Vert \cdot \Vert )\}$.}
\ \par 
\it A polynomial $ F\in {\PP}(\CC )$, $ F\not= 0$ is cyclic (i.e. $ 
\overline{X\espace }=\espace E_{F\espace }=:\espace clos_{\Vert \cdot \Vert 
}(pF:p\in {\PP}(\CC ))$) if and only if $ F(\lambda )\not= \espace 0$, 
$ \forall \lambda \in \Omega _{X}$.\ \par 
\espace \espace \espace In particular, $ \Omega _{H^{2}}=\espace \DD $ 
and so (of course...) a polynomial $ F$ is cyclic in $ H^{2}(\DD )$ 
iff $ F(\lambda )\not= \espace 0$ for $ \lambda \in \DD $.\ \par 
\ \par 
\bf Proof. \rm Indeed, i\it f $ F(\lambda )=\espace 0$ for some $ \lambda 
\in \Omega _{X}$\rm , $ F$ is clearly non cyclic.\ \par 
\espace \espace Conversely, it follows from the Hahn-Banach theorem 
that a linear functional $ \varphi \not= \espace 0$ is NOT bounded 
on a normed space $ X$ if and only if the kernel $ Ker(\varphi )=\espace \{f\in 
X:\espace \varphi (f)=\espace 0\}$ is dense in $ X$. \ \par 
\espace Now, if $ F(z)\not= $ $ 0$, $ \forall z\in \Omega _{X}$, $ F$ 
is a finite product $ F=\espace c\prod (z-\lambda )$, $ c\not= 0$ of 
factors $ z-\lambda $ with $ \lambda \in {\Bbb C}\backslash \Omega _{X}$ 
(or $ F=const=\espace c\espace \not= \espace 0$). Since $ \varphi _{\lambda 
}$, $ \lambda \in {\Bbb C}\backslash \Omega _{X}$ is unbounded, the 
kernel $ Ker(\varphi _{\lambda })=\espace \{p:\espace p=\espace (z-\lambda 
)q,\espace q\in {\PP}(\CC )\}$ is dense in $ X$. The $ z$-cyclicity 
of $ z-\lambda $ follows: there exist polynomials $ q_{k}$ such that 
$ lim_{k}\Vert (z-\lambda )q_{k}-\espace 1\Vert =\espace 0$, and then 
$ F=\espace (z-\lambda )q(z)$ and the polynomial $ q$ is (obviously) 
a multiplier of $ X$, we get $ q\in E_{f}$. Repeating the reasoning 
with the resting zeroes of $ F$, we obtain $ c\in E_{F}$ and so $ E_{F}=\espace 
\overline{X}$. This means that $ F$ is cyclic. $ \bull $\ \par 
\ \par 
\bf Comments. \rm In the setting of this paper, the $ 1$-variable versions 
of typical spaces are the weighted spaces\ \par 
\ \par 
  \centerline{ $ X=\espace l^{p}_{A}(w_{n})=:\espace \{F(z)=\espace \sum 
_{k\geq 0}x_{k}z^{k}:\espace (\sum _{k}\vert x_{k}w_{k}\vert ^{p})^{1/p}<\espace 
\espace \infty \}$,}
\ \par 
\rm where $ 1\leq p\leq \infty $ and $ w_{k}>0$, $ \forall k\geq 1$ 
and $ sup_{k}{\frac{w_{k+1}}{w_{k}}} <\espace \infty $. It is easy 
to see that for these spaces,\ \par 
\ \par 
  \centerline{ \it either $ \Omega _{X}=\espace \{\lambda \in \CC :\espace 
\vert \lambda \vert \leq \espace R\}$ or $ \Omega _{X}=$ $ \{\lambda \in 
\CC :$ $ \vert \lambda \vert <\espace R\}$\rm ,}
\ \par 
\rm where $ R=\espace \underline{lim}_{k}(w_{k}^{1/k})$, depending 
on the quantity $ (\sum _{k}\vert R^{k}/w_{k}\vert ^{p'})^{1/p'}$would 
be finite or not (here $ {\frac{1}{p}} +\espace {\frac{1}{p'}} =\espace 1$).\ \par 
\espace For example, \it for the Bergman-Dirichlet weights $ w_{k}=\espace 
(k+1)^{\gamma }$, $ \gamma \in \RR $, \rm we get $ R=\espace 1$ and 
$ \Omega _{X}=\espace \DD $ for $ \gamma p'\leq \espace 1$ and $ \Omega _{X}=$ 
$ clos\DD $ for $ \gamma p'>\espace 1$ (taking $ 0\cdot \infty =\espace \infty 
$).\ \par 
\ \par 
\bf 1.4(D). The case of several variables, $ H^{2}(\DD ^{N})$, $ N>1$. 
\rm Here, \it no useful cyclicity criterion is known\rm , in particular, 
the direct analog of Smirnov's theorem fails.\ \par 
\ \par 
\bf 1.4(E). Proposition (W.Rudin, [Rud1969]). \it 1) If $ F\in H^{2}(\DD 
^{N})$ is cyclic, it is outer which means\ \par 
\ \par 
  \centerline{ $ log\Big \vert F(0)\Big \vert =$ $ \displaystyle \int _{\TT 
^{N}}log\Big \vert F\Big \vert dm$\rm ,}
\ \par 
\it where $ m=\espace m_{N}$ stands for the normalized Lebesgue measure 
on $ \TT ^{N}$.\ \par 
\espace \espace 2) The following function in $ H^{2}(\DD ^{2})$ is 
outer but not cyclic:\ \par 
\ \par 
  \centerline{ $ F(\zeta_{1},\zeta_{2})=\espace \varphi ({\frac{\zeta_{1}+\zeta_{2}}{2}} 
)$, where $ \varphi (z)=\espace exp({\frac{z+1}{z-1}} ),\espace z\in \DD 
$.}
\ \par 
\espace \bf Outline of the proof. \rm 1) The proof depends on the lower 
semicontinuity of the functional $ \Delta (F)=\espace \displaystyle \int _{\TT 
^{N}}log\Big \vert F\Big \vert dm\espace -\espace log\Big \vert F(0)\Big \vert 
$ ($ \geq \espace 0$) and the properties $ 1\in E_{F}$ and $ \Delta (1)=\espace 
0$.\ \par 
2) $ F$ is outer because the slice functions $ z\longmapsto \espace F(z\xi 
)$, $ z\in \DD $ are outer in $ \DD $ for almost all $ \xi \in \TT ^{2}$ 
(an explicit computation), and the conclusion follows integrating over 
$ \xi $ and using the Fubini theorem.\ \par 
\espace \espace However, $ F$ is not cyclic in $ H^{2}(\DD ^{2})$ because 
the mapping $ f\longmapsto \espace \psi (f),\espace \psi (f)(z)=:\espace f({\frac{1+z}{2}} 
,{\frac{1+z}{2}} \Big )$, $ z\in \DD $, is continuous as $ \psi :H^{2}(\DD 
^{2})\espace \longrightarrow \espace H^{p}(\DD )$ for $ 0<p<1/2$ (follows 
from an estimate of the $ H^{2}(\DD ^{N})$ reproducing kernel (for 
$ N=2$) $ k_{w}(\zeta)=\espace \prod _{i=1}^{N}(1-\zeta_{i}\overline{w}_{i}$)$ 
^{-1}$) and the fact that the image $ \psi (F)=\espace e^{-1}\varphi ^{2}$ 
is not cyclic in $ H^{p}(\DD )$. $\bull $\ \par 
\ \par 
\bf 1.4(F). Polynomials in $ \DD ^{N}$. \rm Rather surprisingly, a 
several variables analog of Proposition 1.4(C) is still 
true in $ \DD ^{N}$ despite the d'Alembert factorization theorem for 
polynomials fails in $ \CC ^{N}$ for $ N>1$. The following genius proof 
is essentially due to J.Ginsberg, J.Neuwirth and D.Newman, 1970.\ \par 
\ \par 
\bf 1.4(G). Theorem ([NGN1970]). \it Every polynomial $ P\in {\PP}(\CC 
^{N})$ nonvanishing in $ \DD ^{N}$ is cyclic in $ H^{2}(\DD ^{N})$\rm .\ \par 
\ \par 
\bf Proof. \rm For $ 0<r<1$, consider $ P_{r}(\zeta)=\espace P(r\zeta)$, 
$ \zeta\in \DD ^{N}$. Observe that $ P_{r}=\espace \sum _{\alpha \in \ZZ 
_{+}^{N}}\hat P(\alpha )r^{\vert \alpha \vert }\zeta^{\alpha }$ belongs 
to the Wiener algebra $ W(\DD ^{N})$, $ \sum _{\alpha \in \ZZ _{+}^{N}}\vert 
\hat P(\alpha )\vert r^{\vert \alpha \vert }<\espace \infty $, and 
$ P_{r}(\zeta)\not= \espace 0$ for $ \zeta\in \overline{\DD }^{N}$, 
so that (by the famous Wiener theorem) $ 1/P_{r}\in W(\DD ^{N})$. Therefore, 
$ {\frac{1}{P_{r}}} \cdot P\in E_{P}$ for all $ r$, $ 0<r<1$.\ \par 
\espace \espace Now, show that\ \par 
\ \par 
  \centerline{ $ \vert {\frac{P(\zeta)}{P_{r}(\zeta)}} \vert \leq \espace 
2^{deg(P)}$ for all $ \zeta\in \DD ^{N}$ and $ 0<r<1$.}
\ \par 
\espace \rm Indeed, if $ N=1$ and $ P(z)\not= \espace 0$ for $ \vert z\vert 
<1$, we factorize $ P=\espace c\prod _{k=1}^{N}(z-z_{k})$ where $ z_{k}\in 
\CC $ and $ \vert z_{k}\vert \geq 1$. It follows\ \par 
\ \par 
  \centerline{ $ \Big \vert {\frac{\displaystyle z-z_{k}}{\displaystyle rz-z_{k}}} 
\Big \vert =\espace \Big \vert 1\espace +\espace {\frac{\displaystyle (1-r)z}{\displaystyle 
rz-z_{k}}} \Big \vert \leq \espace 1+\espace {\frac{\displaystyle (1-r)}{\displaystyle 
\vert z_{k}\vert -r}} \leq \espace 2$}
\ \par 
\rm for all $ z\in \DD $, and the inequality follows.\ \par 
\espace \espace For $ N>1$, we fix $ \zeta\in \DD ^{N}$ and consider 
the slice polynomial $ P_{\zeta}(z)=\espace P(z\zeta)$, $ z\in \DD $, 
$ deg(P_{\zeta})\leq \espace deg(P)$. The above estimate gives $ \vert P(z\zeta)/P(rz\zeta)\vert 
\leq \espace 2^{deg(P)}$ for every $ 0<r<1,\espace z\in \DD ,\espace \zeta\in 
\DD ^{N}$. Passing to the limit $ z\longrightarrow \espace 1$, we get 
the claimed inequality.\ \par 
\espace \espace Finally, $ lim_{r\longrightarrow 1}{\frac{1}{P_{r}}} \cdot 
P=\espace 1\espace $ for the weak convergence in $ H^{2}(\DD ^{N})$, 
which gives $ 1\in E_{P}$ and so $ E_{P}=\espace H^{2}(\DD ^{N})$. 
$ \bull $\ \par 
\ \par 
\bf Comments. \rm It seems that for $ N>1$ - to the contrast with the 
function spaces $ X=$ $ l^{p}_{A}(w_{n})$ in one variable introduced 
above (see Comments Sect. 1.4(B) above) - until now there is \it no 
any simple criteria of polynomial cyclicity \rm for many usual weighted 
spaces $ X=$ $ Bl^{p}(\ZZ _{+}^{N},w_{\alpha })$, $ N>1$, \it excepting 
\rm the cases $ N=2$ and the Hardy-Dirichlet-type spaces $ Bl^{2}(\ZZ 
_{+}^{2},w_{\alpha })$, $ w_{\alpha }=\espace (1+\alpha _{1})^{\gamma _{1}}(1+\alpha 
_{2})^{\gamma _{2}}$ in bidisc $ \DD ^{2}$, [KKRS2019], and the weighted 
Drury-Arveson spaces in the ball $ \BB ^{2}$, [KoV2022]; see definitions 
in Sect. 1.6(B).\ \par 
\ \par 
  \centerline{ \bf 1.5. Several equivalent forms of the $ L^{2}$ DCP.}
\ \par 
\espace \rm It follows from the above discussion that the Hilbert space 
Wintner-Beurling Dilation Completeness Problem has - at least - the 
following equivalent settings (most of them were already mentioned).\ \par 
\ \par 
\bf (I) The DCP for $ f(nx)$ in $ L^{2}_{odd}(-1,1)$.\ \par 
(II) The completeness problem for $ f(z^{n})$ in $ H^{2}_{0}(\DD )$.\ \par 
(III) The DCP in $ l^{2}(\NN )$ for $ D_{n}x=\espace (x_{1},0,..,0,x_{2},0,..,0,x_{3},0,....)$.\ \par 
(IV) The multi-shift cyclicity problem for $ S_{\alpha }$, $ \alpha \in 
\ZZ _{+}(\infty )$ in $ l^{2}(\ZZ _{+}(\infty ))$.\ \par 
(V) The $ M_{\zeta^{\alpha }}$, $ \alpha \in \ZZ _{+}(\infty )$ cyclicity 
on the Hardy space $ H^{2}(\DD _{2}^{\infty })$.\ \par 
(VI) The Chebyshev dynamics cyclicity problem in $ X$,\ \par 
\ \par 
  \centerline{ $ X=\espace L^{2}(-1,1;{\frac{dx}{\sqrt{1-x^{2}} }} )$}
\ \par 
\it consisting to describe the cyclic functions $ f\in X$ under the 
compositions with Chebyshev polynomials $ f\circ T_{n}$\rm , $ n\in \NN 
$, that is the property:\ \par 
\ \par 
  \centerline{ $ span_{X}\Big (f\circ T_{n}:\espace n\in \NN \Big )=\espace 
X$\bf . }
\ \par 
\espace \espace \rm About the latter equivalent form: $ T_{n}$'s stand 
for the classical Chebyshev polynomials\ \par 
\ \par 
  \centerline{ $ T_{n}(x)=\espace Cos(nArccos(x))$, $ n\geq \espace 0$,}
\ \par 
\rm see any book on approximation theory and orthogonal polynomials, 
for example [Riv1990], Chapter 6. Here $ T_{n}$'s are considered as 
applications\ \par 
\ \par 
  \centerline{ $ T_{n}:\espace (-1,1)\longrightarrow \espace (-1,1)$,}
\ \par 
\rm obviously satisfying $ T_{n}\circ T_{m}=$ $ T_{nm}$; see [Riv1990] 
for some properties of this dynamics. It is well known that the sequence 
$ (\sqrt{{\frac{2}{\pi }} } T_{n})_{n\geq 0}$ forms an orthonormal 
basis in $ X$, and so the semigroup of mappings $ f\longmapsto f\circ T_{n}$, 
$ n\in \NN $ is unitarily equivalent to these listed in (I)-(III) above.\ \par 
\ \par 
\espace \espace One can observe that any of the above equivalent forms 
opens its own field of generalizations and applications. In Section 
2 below we deal mostly with presentations III-V because they are closely 
related to many other problems of harmonic and complex analysis.\ \par 
\ \par 
  \centerline{ \bf 1.6. The language of the invariant sequence lattices 
(ISL).}
\ \par 
\espace \espace \rm In previous sections, we presented the DCP in (Hilbert) 
$ L^{2}-l^{2}$ spaces. But not all Banach spaces are Hilbertian. Of 
course, the Hilbert space structure opens a lot of tools and techniques 
for approximation theory (orthogonality, Parseval identity, reproducing 
kernels, etc), but in a number of concrete situations, their usage 
can, in fact, put out of sight some more direct and natural approaches 
and effects. We will show some examples of such situations (see, for 
instance., Sect. 1.6(C) below).\ \par 
\espace \espace In what follows we consider more general function and 
sequence spaces. We always suppose (if it is already not clear from 
the context) that our spaces are separable, and namely the set of polynomials 
(or, finitely supported sequences) is contained and dense in the space 
(for the $ *$-weak topology for spaces as $ l^{\infty }$).\ \par 
\ \par 
\bf 1.6(A) The DCP in Invariant Sequence Lattices (ISL). \rm The following 
setting for the needs of the DCP was introduced in [Nik2023].\ \par 
\espace \espace \espace A sequence Banach space $ X=\espace X(\NN )$ 
\it is refe\rm r\it red to as an \bf "ISL" \it - (Dilation) Invariant 
Sequence Lattice \rm if\ \par 
\ \par 
\it (i) \rm with every $ x\in X$ it contains all sequences $ y=\espace (y_{n})_{n\geq 
1}$ having $ \vert y_{n}\vert \leq \espace \vert x_{n}\vert ,\espace \forall 
n\in {\Bbb N}$, and $ \Vert y\Vert _{X}\leq \espace \Vert x\Vert _{X}$,\ \par 
\ \par 
\it (ii) the dilations $ D_{n}$\ \par 
\ \par 
  \centerline{ $ D_{n}(\displaystyle \sum _{k}x_{k}\delta _{k}):=\espace \displaystyle \sum 
_{k}x_{k}\delta _{nk}$}
\ \par 
\rm are well defined on $ X$, $ x\in X$ $ \Rightarrow \espace D_{n}x\in 
X,\espace \forall n\geq 1$, and the $ 0-1$ unit vectors $ \delta _{k}$ 
belong to $ X$, $ k=1,2,...$\ \par 
\ \par 
\espace \espace Clearly, one can apply a similar definition to a sequence 
space $ X=\espace X(\ZZ _{+}(\infty ))$ on the semigroup of multiindices 
$ \ZZ _{+}(\infty )$. We also define the \it dual lattice $ X'$ \rm as\ \par 
\ \par 
  \centerline{ $ X(\NN )':=\espace \{y=\espace (y_{n}):\espace \sum _{n\geq 
1}\vert x_{n}y_{n}\vert <\espace \infty ,\espace \forall x\in X\}$.}
\ \par 
  \centerline{ $ X(\ZZ _{+}(\infty ))':=\espace \{y=\espace (y_{\alpha }):\espace 
\sum _{\alpha \in \ZZ _{+}  (\infty )}\vert x_{\alpha }y_{\alpha }\vert <\espace 
\infty ,\espace \forall x\in X\}$\rm .}
\ \par 
\rm Notice that always $ X'\subset \espace X^{*}$ (the Banach dual 
space), and if the set of all finitely supported sequences (the linear 
span of $ \delta _{k},\espace k=1,2,...$) is dense in $ X$ (or, alternatively, 
if $ X$ is reflexive) then $ X'=\espace X^{*}$.\ \par 
\espace \espace \espace Clearly, if $ X'=\espace X^{*}$ then $ span_{\sigma 
}(A)=\espace span_{X}(A)$, the norm closed linear hull of a set $ A$ 
co{\"\i}ncides with its weak $ \sigma (X,X')$-closed hull.\ \par 
\espace \espace In particular, all classical spaces $ X=\espace l^{p}({\Bbb N})$ 
($ 1\leq p\leq \infty $) are examples of ISL, as well as Orlicz, Marcinkiewicz 
or Lorentz-type tensor products $ l^{p}\otimes l^{q}\otimes l^{r}\otimes ...$, 
together with their weighted versions $ X(\NN ,w_{n})$,\ \par 
\ \par 
  \centerline{ $ X(\NN ,w_{n})=\espace \Big \{x=\espace (x_{n}):\espace (x_{n}w_{n})_{n}\in 
X\Big \}$,}
\ \par 
\it under the condition $ sup_{k\in \NN }{\frac{\displaystyle w_{nk}}{\displaystyle 
w_{k}}} <\espace \infty $\rm , $ \forall n\in \NN $. In the case $ X=\espace 
l^{p}(\NN ,w_{n})$, $ 1\leq p\leq \infty $, the dual lattice is $ X'=\espace 
l^{p'}(\NN ,1/w_{n})$, $ {\frac{1}{p'}} \espace +\espace {\frac{1}{p}} 
=\espace 1$.\ \par 
\ \par 
\bf 1.6(B). Domains where the Bohr transform exists. \rm Similarly 
to the case $ X=\espace l^{2}(\NN )$ (see 1.2(B)) the Bohr transform 
of $ x\in X=\espace X({\Bbb N})$ is naturally defined on the corresponding 
\it complex domain $ {\Bbb D}^{\infty }_{X'}$\rm ,\ \par 
\ \par 
  \centerline{ $ {\Bbb D}^{\infty }_{X'}=\espace \Big \{\lambda =\espace (\lambda 
_{s})_{s\geq 1}:\espace (\lambda ^{\alpha (n)})_{n\geq 1}\in X'\Big \}$,}
\ \par 
\rm or, in the additive writing, for $ x\in X({\Bbb Z}_{+}(\infty ))$,\ \par 
\ \par 
  \centerline{ $ {\Bbb D}^{\infty }_{X'}=$ $ \Big \{\lambda =$ $ (\lambda 
_{s})_{s\geq 1}:$ $ (\lambda ^{\alpha })_{\alpha \in {\Bbb Z}_{+}  (\infty 
)}\in X({\Bbb Z}_{+}(\infty ))'\Big \}$.}
\ \par 
\rm Precisely,\ \par 
\ \par 
  \centerline{ $ Bx(\lambda )=\espace \displaystyle \sum _{\alpha \in 
{\Bbb Z}_{+}  (\infty )}x_{\alpha }\lambda ^{\alpha },\espace \lambda \in 
{\Bbb D}^{\infty }_{X'}$\bf , $ \forall x\in X({\Bbb Z}_{+}(\infty ))$\rm .}
\ \par 
\rm Since the above series are absolutely convergent, they represent 
functions holomorphic on the interior part of the corresponding domain. 
In fact, since $ X$ and $ X'$ are lattices, $ \lambda =$ $ (\lambda _{s})_{s\geq 
1}\in {\Bbb D}^{\infty }_{X'}$ and $ \vert \mu _{s}\vert \leq \espace \vert 
\lambda _{s}\vert $ ($ \forall s\geq 1$) entail $ \mu \in {\Bbb D}^{\infty 
}_{X'}$, so that - following the standard complex analysis terminology 
- $ {\Bbb D}^{\infty }_{X'}$ is \it a complete Reinhardt domain \rm in 
$ {\Bbb C}^{\infty }$ (in fact, its interior part).\ \par 
\espace \espace The images $ BX(\NN )$, $ BX({\Bbb Z}_{+}(\infty ))$ 
are Banach spaces (and lattices) equipped with the norm (and the order) 
induced from $ X$. It is clear that \it the evaluation functionals\ \par 
\ \par 
  \centerline{ $ x\espace \longmapsto \espace Bx(\lambda )$}
\ \par 
\rm are continuous on $ X$ for every $ \lambda \in {\Bbb D}^{\infty }_{X'}$(even 
for the weak $ \sigma (X,X')$ topology), so that we get for free the 
following lemma.\ \par 
\ \par 
\espace \bf General Beurling Lemma\rm .\ \par 
\ \par 
  \centerline{ \it If a vector $ x\in X(\NN )$ is dilation cyclic THEN 
$ Bx(\lambda )\not= \espace 0$, $ \forall \lambda \in {\Bbb D}^{\infty }_{X'}$. 
$\bull $}
\ \par 
\espace \espace \espace \it The explicit form of the domains $ {\Bbb D}^{\infty 
}_{X'}$ \rm needs some computations transforming a summability of $ 
\lambda ^{\alpha }$, $ \lambda =\espace (\lambda _{1},\lambda _{2},...)$ 
into those for $ \lambda _{k},\espace k\in \NN $ (usually using the 
Euler product formula $ \displaystyle \sum _{\alpha }\lambda ^{\alpha }=\espace 
\displaystyle \prod _{k\geq 1}(1-\lambda _{k})^{-1}$ for $ \lambda \in 
l^{1}(\NN )$, $ \vert \lambda _{k}\vert <\espace 1,\espace \forall k$). 
Some computations are given in [Nik2023]:\ \par 
\ \par 
- for $ X=\espace l^{p}$, $ 1\leq p\leq \infty $, the $ {\Bbb D}^{\infty }_{X'}$ 
is an $ l^{p'}$-part of the \it multidisc\rm :\ \par 
\ \par 
  \centerline{ $ {\Bbb D}^{\infty }_{X'}=\espace \espace {\Bbb D}^{\infty }_{p'}=$: 
$ \Big \{\lambda =$ $ (\lambda _{s})_{s\geq 1}:$ $ \Big \vert \lambda _{s}\Big \vert 
<1;\espace \lambda \in l^{p'}\Big \}$ for $ 1<p\leq \infty $,}
\ \par 
\rm and for $ X=\espace l^{1}$, $ {\Bbb D}^{\infty }_{X'}=$ $ \overline{{\Bbb D}}^{\infty 
}=:$ $ \Big \{\lambda =$ $ (\lambda _{s})_{s\geq 1}:$ $ \Big \vert \lambda 
_{s}\Big \vert \leq 1\Big \}$; shortening the notation, $ {\Bbb D}^{\infty 
}_{(l^{p}  )'}=$ $ {\Bbb D}^{\infty }_{p'}$(and $ \overline{{\Bbb D}}^{\infty 
}$ for $ p=1$);\ \par 
- for \it Hardy-Dirichlet-Bergman-type spaces $ X=\espace l^{p}({\Bbb Z}_{+}^{N},w_{\alpha 
}(\gamma ))$ \rm in several (finite number) variables,\ \par 
\ \par 
  \centerline{ $ w_{\alpha }(\gamma )=\espace \displaystyle \prod _{j=1}^{N}(1+\alpha 
_{j})^{\gamma _{j}}$, $ \alpha \in \ZZ _{+}^{N}$ where $ \gamma =\espace (\gamma 
_{j})\in \RR ^{N}$,}
\ \par 
\rm the domain $ {\Bbb D}^{\infty }_{X'}$ is $ {\Bbb D}^{N}$, if $ \displaystyle \sum 
_{j}\gamma _{j}\leq \espace 1/p'$ (the "non-algebra case"), and is 
$ \overline{{\Bbb D}}^{N}$ if $ 1/p'<\espace min_{j}\gamma _{j}$ (the 
"algebra case");\ \par 
- for the \it Drury-Arveson-type spaces\ \par 
\ \par 
  \centerline{ $ X=$ $ {\goth D}^{p}_{s}=$ $ l^{p}({\Bbb Z}_{+}(\infty ),w_{\alpha 
}(s))$\rm , where $ w_{\alpha }=$ $ \Big ({\frac{\displaystyle \alpha !}{\displaystyle 
\vert \alpha \vert !}} \Big )^{1/p'}\cdot (\Big \vert \alpha \Big \vert +1)^{s}$,}
\ \par 
$ s\in \RR $\rm , and $ \alpha !=$ $ \alpha _{1}!\alpha _{2}!...$, 
$ \vert \alpha \vert =$ $ \alpha _{1}+\alpha _{2}+...$ ($ \alpha \in {\Bbb Z}_{+}(\infty 
)$), $ s\in {\Bbb R}$ (the classical case is $ p=\espace 2$ and $ s=\espace 
0$), \it the domain $ {\Bbb D}^{\infty }_{X'}$ for $ sp'\leq $ $ 1$, 
is the open unit "$ l^{p'}$-ball" $ {\Bbb B}_{p'}^{\infty }$,\ \par 
\ \par 
  \centerline{ $ {\Bbb D}^{\infty }_{X'}=\espace {\Bbb B}_{p'}^{\infty }=:\espace 
\{\lambda =(\lambda _{j})_{j\geq 1}\in {\Bbb C}^{\infty }:\espace \sum 
_{j\geq 1}\vert \lambda _{j}\vert ^{p'}<\espace 1\}$,}
\ \par 
\it and for $ sp'>\espace 1$ it is the closed "$ l^{p'}$-ball"\ \par 
\ \par 
  \centerline{ $ {\Bbb D}^{\infty }_{X'}=$ $ \overline{{\Bbb B}}_{p'}^{\infty 
}=:$ $ \{\lambda =(\lambda _{j})_{j\geq 1}\in {\Bbb C}^{\infty }:$ 
$ \sum _{j\geq 1}\vert \lambda _{j}\vert ^{p'}\leq \espace 1\}$\rm .}
\ \par 
\bf Remark on the polynomial cyclicity: \rm If $ F=\espace Bx\in BX({\Bbb Z}_{+}(\infty 
))$ is a polynomial, it depends on a finite number of variables, say 
$ N$, and so for its cyclicity in $ BX({\Bbb Z}_{+}(\infty ))$, we 
are restricted to a finite dimensional section $ {\Bbb D}^{\infty }_{X'}\bigcap 
\CC ^{N}$ which, for the mentioned above examples, will be the polydiscs 
$ {\Bbb D}^{N}$ or $ \overline{{\Bbb D}}^{N}$, or balls $ {\Bbb B}_{p'}^{N}$ 
or $ \overline{{\Bbb B}}_{p'}^{N}$. See [Nik2023] for more details.\ \par 
\espace \espace Moreover, if $ l^{1}(\NN )\espace \subset \espace X(\NN 
)$ (as it will be in Section 2 below), it would be $ {\Bbb D}_{1}^{\infty }\subset 
$ $ {\Bbb D}_{X'}^{\infty }\subset $ $ \overline{{\Bbb D}}_{\infty }^{\infty 
}$.\ \par 
\ \par 
\bf 1.6(C) A general form of a Haar Lemma. \rm We show the advantages 
of the ISL setting giving a stronger and more general version of a 
Haar Lemma from 1925 (probably, the very first dilation completeness 
claim), see also 1.8(B) below where yet another proof (inspired by 
the original Haar's approach) is presented (in a dual form).\ \par 
\espace \espace A sequence $ x=\espace (x_{k})_{k\in \NN }$ is called 
\it totally multiplicative\rm , or a \it semicharacter\rm , if $ x_{k}x_{n}=\espace 
x_{kn}$, $ \forall k,n\in \NN $. In particular, the constant sequence 
$ 1=$ $ (1,1,...)$ (as in the original form of the Haar Lemma, see 
1.8(B)) or, generally, power-like sequences $ (n^{\gamma })_{n\in \NN 
}$, $ \gamma \in \RR $, are, of course, semicharacters. Clearly, $ x_{1}=\espace 
1$ for every nonzero semicharacter.\ \par 
\ \par 
\bf Proposition ([Nik2023]). \it Any nonzero semicharacter $ x$, $ x\not= 
0$, lying in an \bf ISL $ X$\it , is $ \sigma (X,X')$-cyclic for the 
dilation semigroup $ (D_{n})$, i.e. $ E_{x}=X$, where\ \par 
\ \par 
  \centerline{ $ E_{x}=\espace span_{\sigma }\Big (D_{n}x:\espace n\in 
{\Bbb N}\Big )$\bf .}
\ \par 
\it (So, in the case when $ X'=\espace X^{*}$, it is norm cyclic).\ \par 
\ \par 
\espace \espace \espace \rm Notice that the original Haar's statement 
(see 1.8(B) below) corresponds to the constant sequence $ 1=$ $ (1,1,...)$ 
in $ X=\espace l^{\infty }(\NN )$. Our proof takes just 10 lines, and 
is absolutely elementary.\ \par 
\ \par 
\espace \espace \espace \bf Proof. \rm Given $ x\in X$, define the 
sequences $ x(s)\in E_{x}$ as follows:\ \par 
\ \par 
  \centerline{ $ x(s)=:\espace (id-x_{p_{s}}D_{p_{s}})x(s-1),$ $ s=$ 
$ 1,..;\espace x(0)=\espace x,$}
\ \par 
\rm where (as before) $ p_{1},\espace p_{2},...$ are consecutive primes. 
By multiplicativity, all coordinates of $ x(1)$ with indices in $ 2{\Bbb N}$ 
are zero, whereas all others are the same as for $ x(0)$, and next, 
all coordinates of $ x(2)$ with indices in $ 3{\Bbb N}$ are zero, whereas 
all others are the same as for $ x(1)$, etc.\ \par 
\espace \espace Moreover, $ \vert x(s)_{j}\vert \leq \espace \vert x_{j}\vert 
$ for every $ s$ and $ j$, so that $ (\sigma )lim_{s}x(s)=\espace \delta 
_{1}\in E_{x}$, and hence $ \delta _{n}\in E_{x}$ ($ \forall n\geq 1$). 
But clearly, $ Lin(\delta _{n}:n\geq 1)$ is $ \sigma (X,X')$-dense 
in $ X$. $ \bull $\ \par 
\ \par 
\bf Corollary (A.Haar, 1925). \it The sequence $ 1=$ $ (1,1,...)$ is 
$ D_{n}-$cyclic in $ X=$ $ l^{\infty }(\NN )$ for $ \sigma (l^{\infty },l^{1})$ 
topology. $ \bull $\ \par 
\ \par 
\bf Comments. (a) \rm For a partial case of the Hilbert space $ X=$ 
$ l^{2}(\NN )$, the above Proposition, that is the $ D_{n}-$cyclicity 
of totally multiplicative sequences, was proved already in [HarW1948] 
using rather involved techniques based on the M\"obius inversion formula 
(see below 1.8(A)) and specific properties of $ l^{2}$. \ \par 
\bf (b) \rm The Corollary implies the completeness of $ D_{n}1$, $ n\geq 
1$ in every ISL $ X\supset \espace l^{1}(\NN )$, in particular in any 
$ l^{p}(\NN ,n^{\gamma })$ for $ 1\leq p<\infty $, $ \gamma <\espace -1/p$. 
Moreover, for the case $ p=2$, using the isomorphic setting in Hardy-type 
spaces $ H^{2}_{0}(\DD ,w(r))$ (see 1.1(C) above), the Corollary gives 
the completeness of \it the Lambert system\ \par 
\ \par 
  \centerline{ $ {\frac{\displaystyle z^{n}}{\displaystyle 1-z^{n}}} ,\espace 
n\in \NN ,$}
\ \par 
\rm in any weighted Hardy-Bergman space $ H^{2}_{0}(\DD ,w(r))$ with 
a radial weight such that\ \par 
\ \par 
  \centerline{ $ \Big \Vert f\Big \Vert ^{2}=\espace \displaystyle \int _{\DD 
}\Big \vert f(z)\Big \vert ^{2}w(r)dxdy$, \it and $ \displaystyle \int _{0}^{1}{\frac{\displaystyle 
w(r)}{\displaystyle 1-r}} dr<\espace \infty $\rm . $ \bull $}
\ \par 
\ \par 
  \centerline{ \bf 1.7\rm . \bf Geometric properties of dilated systems.}
\ \par 
\bf 1.7(A) Minimality of $ D_{n}f=\espace f(nx)$, $ f\in L^{2}_{odd}(-1,1)$. 
\rm As we will see in Sect. 1.8(A) below, the minimality (i.e. the 
existence of a dual biorthogonal system $ (\varphi _{n})_{n\geq 1}$, 
$ (D_{n}f,\varphi _{k})=\espace \delta _{n,k}$, $ \varphi _{k}\in L^{2}$) 
was, in fact, already known to P.Chebyshev [Che1859]. However, the 
explicit claim is rather folkloric and is presented in several papers 
of the beginning period of the DCP (see for example [HarW1948]): for 
every $ f=\espace \sum _{k\geq 1}\hat f(k)Sin(k\pi x)$, $ f\not= \espace 0$, 
the system $ (D_{n}f)$ is minimal, and moreover, there exists a (unique 
if $ \hat f(1)\not= \espace 0$) polynomial biorthogonal $ (\varphi _{k})$ 
(and there are no others if, in addition, $ (D_{n}f)$ is complete). 
The next sub-paragraph shows that the minimality property still holds 
in any ISL $ X$.\ \par 
\espace \espace \espace In fact, nowadays, the claim is rather easy 
since, for every $ x\in X(\NN )$ having $ x_{1}\not= \espace 0$ and 
for every $ N$, the matrix of the first $ N$ entries (Fourier coefficients 
in the case of $ L^{2}_{odd}(-1,1)$) $ \Big ((D_{n}x)_{k}\Big )_{1\leq 
n,k\leq N}$ is triangular with a nonzero diagonal; the biorthogonals 
$ \varphi _{k}$ can be found recurrently.\ \par 
\espace \espace \espace Historically, it was different: in all papers 
in question (see the reference list), in order to construct a biorthogonal, 
the Dirichlet convolutions and/or the \it M\"obius inversion formula 
\rm were used. The latter, in general has played a distinguished role: 
for example, for Romanov's two papers [Rom1946], [Rom1951], one of 
the principal goals was to show the capacity of M\"obius' formula (applied 
for sequences in a Hilbert space) to produce a flow of new arithmetically 
interesting identities (up to deriving some Ramanujan formulas).\ \par 
\espace \espace For the classical Hilbert space setting of $ X=\espace l^{2}(\NN 
)$ and $ BX=\espace H^{2}(\DD ^{\infty }_{2})$, \it a very transparent 
construction \rm of a biorthogonal to $ D_{n}x$ system (which can be 
easily transformed in a rigorous proof) comes from the Bohr transform 
and the formal power series, as follows (in [HarW1948], instead, the 
Dirichlet convolutions are used):\ \par 
\espace - given the Bohr form of dilated functions $ F(\zeta)\zeta^{\alpha 
}$, $ \alpha \in \ZZ _{+}(\infty )$, we are looking for a family of 
polynomials $ P_{\alpha }$ satisfying $ (F(\zeta)\zeta^{\alpha },P_{\beta 
})=\espace \delta _{\alpha ,\beta }$ for all $ \alpha ,\beta \in \ZZ _{+}(\infty 
)$ (the scalar product in $ L^{2}(\TT ^{\infty })$). These equations 
can be seen as $ (\zeta^{\alpha },P_{\beta }\overline{F(\zeta)}
)=\espace \delta _{\alpha ,\beta }$ for $ \alpha ,\beta \in \ZZ _{+}(\infty )$,which 
is possible only if $ P_{\beta }\overline{F(\zeta)}$ is the projection 
$ P_{+}{\frac{\displaystyle \zeta^{\beta }}{\displaystyle \overline{F(\zeta)}}} 
$ on $ \ZZ _{+}(\infty )$ of the (formal) Fourier series\ \par 
\ \par 
  \centerline{ $ {\frac{\displaystyle \zeta^{\beta }}{\displaystyle \overline{F(\zeta)}}} 
=\espace \displaystyle \sum _{\alpha \in \ZZ _{+}  (\infty )}\overline{a}_{\alpha 
}\zeta^{\beta -\alpha }$, $ \zeta\in \TT ^{\infty }$ where $ a_{\alpha }=\espace 
(1/F)\hat (\alpha )$.}
\ \par 
\rm Setting $ P_{\beta }=\espace P_{+}{\frac{\displaystyle \zeta^{\beta }}{\displaystyle 
\overline{F(\zeta)}}} $ by definition, we clearly obtain the polynomials 
biorthogonal to $ F(\zeta)\zeta^{\alpha }$. $ \bull $\ \par 
\ \par 
\bf 1.7(B) Uniform Minimality of $ D_{n}f=$ $ f(nx)$, $ f\in L^{2}_{odd}(-1,1)$\rm . 
By definition, the property means that there exists a dual biorthogonal 
$ (\varphi _{k})$ having $ sup_{k\geq 1}\Vert \varphi _{k}\Vert <\espace \infty 
$. Regarding the dilated system in $ L^{2}(\TT ^{\infty })$ in the 
form $ \zeta^{\alpha }Bf(\zeta),\espace \alpha \in \ZZ _{+}(\infty )$ 
it is rather obvious that the property is equivalent to the fact that 
$ Bf(\zeta)\not= \espace 0$ a.e. on $ \TT ^{\infty }$ and $ {\frac{\displaystyle 1}{\displaystyle 
Bf}} \in L^{2}(\TT ^{\infty })$; in this case (one of the) biorthogonal 
is $ \Big (P_{+}{\frac{\displaystyle \zeta^{\beta }}{\displaystyle \overline{Bf}(\zeta)}} 
:\espace \beta \in \ZZ _{+}(\infty )\Big )$. For the first time, the 
property was (implicitly) considered in [HarW1948], and then explicitly 
settled in [HLS1997]; see also [Nik2018b], and [Mit2017] for the case 
of polynomials.\ \par 
\ \par 
\bf 1.7(C) Orthonormal sequences of dilations $ D_{n}f,\espace n\in \NN 
$ \rm in $ L^{2}_{odd}(-1,1)$ were the first subjects considered from 
the very beginning of the period described in Sect. 1.8(C) below, [Win1944], 
[Rom1946], [Rom1951], [Bou1946]. In particular, it is proved in the 
last two papers that the sequence $ (D_{n}f,$ $ n\in \NN )$ is orthonormal 
in $ L^{2}_{odd}(-1,1)$ if, and only if, $ \Big \vert Bf(\zeta)\Big \vert =\espace 
1$ a.e. on $ \TT ^{\infty }$ (in our language). (Notice, that nowadays, 
the claim seems to be also rather obvious: \it indeed\rm , the orthogonality 
property means that the mapping $ p(\zeta)\espace \longmapsto \espace p(\zeta)Bf(\zeta)$ 
is an $ L^{2}-$isometry on the set of all polynomials in $ H^{2}(\TT ^{\infty 
})$, which property easily extends to an isometry property on the manifold 
of all "trigonometric polynomials" by $ \overline{\zeta}^{\beta }p\espace 
\longmapsto \espace \overline{\zeta}^{\beta }pBf$; but the latter manifold 
is dense in $ L^{2}(\TT ^{\infty })$, and so the property is equivalent 
to $ \Big \vert Bf(\zeta)\Big \vert =$ $ 1$ a.e. on $ \TT ^{\infty }$. 
$\bull $).\ \par 
\espace \espace It follows that the only case when the sequence $ (D_{n}f)_{n\geq 
1}$ forms an ON basis in $ L^{2}_{odd}(-1,1)$ is the constant case 
$ Bf=\espace \lambda $, $ \vert \lambda \vert =\espace 1$, so that 
the case $ f=\espace \lambda \sqrt{2} \cdot Sin(\pi x)$ (because, in 
addition, it should be $ Bf,{\frac{1}{Bf}} \in H^{\infty }(\DD ^{\infty }_{2})$ 
(see 1.7(D) below), and hence $ \vert Bf(\zeta)\vert \leq \espace 1$ 
and $ \vert 1/Bf(\zeta)\vert \leq \espace 1$ for $ \zeta\in \DD ^{\infty }_{2}$ 
which gives $ Bf(\zeta)=\espace const$).\ \par 
\espace \espace \espace Yet another interesting property related to 
orthogonality was observed in [Rom1946], [Rom1951]: for many dilated 
systems $ D_{n}f,\espace f\in L^{2}_{odd}(-1,1)\espace $having an arithmetic 
origin, the Gram-Schmidt orthogonalization process is simply given 
by the M\"obius transformation (!) (the transformation is discussed 
in Sect. 1.8(A) below). Namely, in its general form, the mentioned 
observation says: given a sequence $ (f_{n})_{n\in \NN }$ whose Gram 
matrix satisfies the "$ D-$property" $ (f_{n},f_{m})=\espace g(GCD(n,m))$, 
where $ g$ stands for a function on $ \NN $, its \it M\"obius transforms 
$ b_{n}=:\espace \sum _{d\vert n}\mu ({\frac{n}{d}} )f_{d}$ \rm are 
pairwise orthogonal. As examples, many concrete systems of the form 
$ f_{n}=\espace a_{n}f(nx)$, $ f(x)=\espace F(\{x\})$ in $ L^{2}(0,1)$ 
are considered; in particular for $ F(x)=\espace -log(2\vert Sin(\pi x)\vert 
)$ with $ a_{n}=\espace {\frac{\sqrt{12} }{\pi }} n$, we have $ (f_{n},f_{m})=\espace 
GCD(n,m)^{2}$, and so the above property follows.\ \par 
\ \par 
\bf 1.7(D) Riesz bases and frames of dilations $ D_{n}f,$ $ n\in \NN $ 
\rm in $ L^{2}_{odd}(-1,1)$. \it A Riesz basis sequence $ (f_{n})$ 
\rm in a Hilbert space is defined by the property\ \par 
\ \par 
  \centerline{ $ c\displaystyle \sum _{n}\Big \Vert a_{n}f_{n}\Big \Vert ^{2}\leq 
\espace \Big \Vert \displaystyle \sum _{n}a_{n}f_{n}\Big \Vert ^{2}\leq 
\espace C\displaystyle \sum _{n}\Big \Vert a_{n}f_{n}\Big \Vert ^{2}$, 
$ \forall a_{n}\in \CC $, where $ 0<c,C<\espace \infty $,}
\ \par 
\rm and such a sequence is said \it a Riesz basis \rm if, additionally, 
it is complete in the space. V.Ya.Kozlov claimed in [Koz1948b] that 
a system $ D_{n}f=$ $ f(nx)$\bf , $ f\in X=\espace L^{2}_{odd}(-1,1)$ 
\rm is a Riesz basis in $ X$ if\ \par 
\ \par 
  \centerline{ $ Bf,{\frac{1}{Bf}} \in H^{\infty }(\DD ^{\infty }_{2})$.}
\ \par 
\espace \rm Kozlov's claim is passed unnoticed, and the question was 
anew treated 20 years later in [GN1968] (under an additional hypothesis). 
Finally, in [HLS1997], [HLS1999] it was proved that the above boundedness 
conditions (in the form of the Dirichlet series $ Bf(K^{t})$, see 1.2(C)) 
are equivalent to the Riesz basis property of $ D_{n}f$ (followed with 
an interesting discussion but with no references to [Koz1948b]).\ \par 
\espace \espace \espace The following short argument is, in fact, \bf a 
proof \rm of the claimed criterion: using the language of the Bohr 
transform, and so dealing with $ \zeta^{\alpha }Bf(\zeta)$ in $ H^{2}(\DD 
^{\infty }_{2})$, the property is equivalent to say that the mapping 
$ p\espace \longmapsto \espace pBf$ is bounded on $ H^{2}(\DD ^{\infty }_{2})$ 
and extends to an automorphism of that space, which is, of course, 
equivalent to $ Bf,\espace {\frac{1}{Bf}} \in H^{\infty }(\DD ^{\infty }_{2})$. 
Moreover, using the setting on $ L^{2}(\TT ^{\infty })$, it is also 
clear that $ (BD_{n}f)_{n\geq 1}$ is a the Riesz basis sequence iff 
$ Bf,{\frac{1}{Bf}} \in L^{\infty }(\TT ^{\infty })$. $ \bull $\ \par 
\espace \espace \espace Finally, we would like to notice that for the 
dilated systems there is no difference between the Riesz basis property 
and the \it frame property\rm . Recall that by definition, a sequence 
$ D_{n}f,$ $ n\in \NN $ is \it a frame \rm in $ L^{2}_{odd}(-1,1)$, 
if there exist constants $ c,\espace C>\espace 0$ such that\ \par 
\ \par 
  \centerline{ $ c\displaystyle \sum _{n}\Big \vert (h,D_{n}f)\Big \vert ^{2}\leq 
$ $ \Big \Vert h\Big \Vert ^{2}\leq $ $ C\displaystyle \sum _{n}\Big \vert (h,D_{n}f)\Big \vert 
^{2}$, $ \forall h\in L^{2}_{odd}(-1,1)$.}
\ \par 
\espace \espace \rm One can easily see that, in fact, a frame $ (D_{n}f)_{n\geq 
1}$ is already a Riesz basis in $ L^{2}_{odd}(-1,1)$ because it is 
minimal and complete.\ \par 
\ \par 
\bf 1.7(E) Schauder bases of dilated functions $ D_{n}f,$ $ n\in \NN $ 
in $ L^{2}_{odd}(-1,1)$. \rm Let $ f=\espace \sum _{k\geq 1}\hat f(k)Sin(\pi 
kx)$, $ \hat f(1)\espace \not= \espace 0$, and $ (\varphi _{k})_{k}$ 
a biorthogonal system to $ (D_{n}f)_{n}$. The question of Schauder 
bases consists of the norm convergence of certain partial sums\ \par 
\ \par 
  \centerline{ $ lim_{n}\Big (\displaystyle \sum _{k\in S_{n}}(f,\varphi _{k})D_{k}f\Big )\espace 
=\espace f$, where $ S_{n}\subset \espace \NN $, $ S_{n}\nearrow \NN $,}
\ \par 
$ S_{n}$ \rm being finite subsets forming a kind of partial sums of 
the formal biorthogonal expansion $ \displaystyle \sum _{k}(f,\varphi _{k})D_{k}f$. 
After the Bohr transform, it could give\ \par 
\ \par 
  \centerline{ $ lim_{n}\Big (\displaystyle \sum _{\alpha \in \alpha (S_{n}  )}(Bf,B\varphi 
_{k(\alpha )})\zeta^{\alpha }Bf\Big )$ $ =$ $ Bf$,}
\ \par 
\rm (convergence in $ H^{2}(\DD ^{\infty }_{2})$) where $ \alpha (S_{n})\subset 
\espace \ZZ _{+}(\infty )$, $ \alpha :\espace k\longmapsto \alpha (k)$ 
stands for the Euclid prime decomposition exponents. A few known facts 
about Schauder bases of dilations are rather fragmentary; they are 
commented in Subsection 1.8(E) below.\ \par 
\ \par 
\espace \espace The next subsection contains short notes on the history 
of the DCP, as well as a new proof of the original form of A.Haar's 
duality statement concerning the DCP in $ l^{\infty }(\NN )$ (1925).\ \par 
\ \par 
\ \par 
  \centerline{ \bf 1.8. Short historical comments on dilated systems.}
\ \par 
\bf 1.8(A) P.L.Chebyshev, A.A.Markov, and N.I.Akhiezer. \rm One of 
the earliest occurences of the periodic dilated systems $ f(nx)$ for 
the needs of approximations could be a paper of P.Chebyshev [Che1859] 
where the system of step functions\ \par 
\ \par 
  \centerline{ $ D_{n}f=\espace Sign(Sin(\pi nx))$}
\ \par 
\rm was considered in the space $ L^{2}(0,1)$. Motivated by representation 
formulas for some arithmetic functions, P.Chebyshev explicitly found 
the biorthogonal system $ \varphi _{k}(x)$ and used partial sums $ \sum 
(p,\varphi _{k})D_{k}f$ for approximation of a given function $ p$ 
(a polynomial in his case). Chebyshev's construction of $ \varphi _{k}$ 
makes use the \it M\"obius inversion formula\ \par 
\ \par 
  \centerline{ $ a_{n}=\espace \displaystyle \sum _{d\vert n}b_{d\espace }(n=1,2,...)\espace 
\Leftrightarrow \espace b_{n}=\espace \displaystyle \sum _{d\vert n}\mu 
({\frac{\displaystyle n}{\displaystyle d}} )a_{d\espace }(n=1,2,...)$\rm ,}
\ \par 
\rm (holds for every complex sequences $ a=\espace (a_{j})_{j\geq 1}$ 
and $ b=$ $ (b_{j})_{j\geq 1}$), as well as the multiplicativity property 
of the Fourier $ Sin$-coefficients of $ f=\espace Sign(Sin(\pi x))$.\ \par 
\espace In fact, the M\"obius inversion formula, in terms of the Bohr 
transform, means simply that\ \par 
\ \par 
  \centerline{ $ Ba=\espace B1\cdot Bb\espace \Leftrightarrow \espace Bb=\espace 
{\frac{\displaystyle 1}{\displaystyle B1}} \cdot Ba$,}
\ \par 
\rm where $ 1=\espace (1,1,...),\espace B1(\zeta)=\espace \prod _{k\geq 
1}{\frac{1}{1-\zeta_{k}}} $ for $ \sum _{k}\vert \zeta_{k}\vert <\espace \infty 
$, $ \vert \zeta_{k}\vert <\espace 1$ ($ k\geq 1$).\ \par 
\espace \espace \espace Much later, the same techniques were used by 
A.A.Markov [Mar1898] for the biorthogonal system to $ D_{n}f=$ $ Sign(Cos(\pi 
nx))$, and then in almost all papers on the geometry of dilated systems: 
started from [Win1944] and [Rom1946], continued in [HarW1948], [Har1947], 
[Ahi1947b] and in several sequel papers of the same authors, and until 
V.Vasyunin's paper [Vas1995] on B.Nyman's form of the (RH) (see comments 
in Sections 1.9-1.10 below). See also some surveys of the field [Que2015], 
[Nik2023] and [HaS2025] (these papers did not mention Chebyshev, Markov 
and Akhiezer).\ \par 
\espace \espace \espace It should be mentioned a beautiful presentation 
and explanations of Chebyshev and Markov results in N.I.Akhiezer's 
"Comments" [Ahi1947] to the Russian translation of [Che1859]. In particular, 
these comments contain the proof of an important result - one of the 
first dilation completeness theorems:\ \par 
\ \par 
  \centerline{ $ L^{2}(0,1)=$ $ span_{L^{2}}(\espace Sign(Sin(\pi nx)):\espace 
n\geq 1)$. }
\ \par 
\rm During the XX century, this last theorem was rediscovered many 
times with similar M\"obius-inversion-proofs (V.Kozlov, A.Wintner, 
P.Hartman, and others, some details are scattered throughout this survey); 
all these proofs are based (sometimes implicitly) on the multiplicativity 
of the Fourier coefficients of the given function $ f$; a new and completely 
elementary proof (and with a more general statement) is presented in 
1.6(C) above.\ \par 
\ \par 
\bf 1.8(B) A.Haar's duality statement. \rm Clearly, the dual (equivalent) 
statement to the completeness $ X=\espace span_{X}(D_{n}x:\espace n\geq 
1)$ is \it a uniqueness theorem \rm saying\ \par 
\ \par 
  \centerline{ $ \Big (\varphi \in X^{*},\espace (D_{n}f,\varphi )=\espace 
0,\espace \forall n\geq 1\Big )\espace \Rightarrow \espace \varphi =\espace 
0$.}
\ \par 
\rm Yet another version holds for a predual space $ X'$ such that $ 
(X')^{*}=\espace X$, just replacing the completeness with the "weak 
star $ \sigma (X,X')$ completeness" (and so using the hulls $ span_{\sigma 
(X,X')}$ instead of $ span_{X}$). The first known uniqueness theorem 
of this kind is the following.\ \par 
\ \par 
\bf A.Haar's Lemma (1925). \it If $ a_{k}\in {\Bbb C}$\rm , $ \sum _{k\geq 
1}\vert a_{k}\vert <\espace \infty $ \it and $ \displaystyle \sum _{k\geq 
1}a_{nk}=$ $ 0$ \rm ($ \forall n\geq 1$), then $ a_{j}=$ $ 0$, $ \forall j\geq 
1$.\ \par 
\ \par 
\espace \espace \espace By the duality, Haar's Lemma means that \it the 
constant sequence\ \par 
\ \par 
  \centerline{ $ 1=\espace (1,1,...)$}
\ \par 
\it is a $ (D_{n})$-cyclic vector in $ l^{\infty }({\Bbb N})$ for the 
weak-* topology $ \sigma (l^{\infty },l^{1})$\rm .\ \par 
\ \par 
\espace \espace It seems that the lemma first appeared in G.Polya and 
G.Szeg\"o Problem Book [PSz1925], Part I, N{\char'27}129 with a proof 
attributed to Alfred Haar (without detailed references). Much later, 
in [Que2015], p.294, the proposition is referred to as just "a simple 
classical lemma" and is proved making use some specific procedures 
(related to the sieve of Eratosthenes and the M\"obius inversion formula).\ \par 
\espace \espace \espace To the contrary, Haar's original proof is completely 
elementary and is based on a simple set-theoretical identity (in [PSz1925], 
it is called "logic theoretical"). However, the multiplicative nature 
of the sequence $ {\bf 1}$ has been rather covered up. Below we give 
a simple measure theoretic proof of the above \it Haar's Lemma\rm .\ \par 
\ \par 
\bf Proof of the Lemma. \rm Let $ \mu $ be a (complex valued) measure 
on $ \NN $ defined by $ \mu (\{k\})=\espace a_{k}$, $ k\in \NN $. Denote 
$ A_{m}=\espace m\NN $ (an arithmetic progression), $ m=1,2,...$, and 
let $ n\in \NN $. Since $ A_{n}=\Big \{n\Big \}\displaystyle \bigcup \Big (\displaystyle \bigcup 
_{k\geq 2}A_{kn}\Big )$ and $ \mu A_{n}=\espace 0$,\ \par 
\ \par 
  \centerline{ $ 0=\espace \mu (A_{n})=\espace \mu \{n\}\espace +\espace \mu 
(\displaystyle \bigcup _{k\geq 2}A_{kn})=\espace a_{n\espace }+\espace \mu 
(\displaystyle \bigcup _{k\geq 2}A_{kn})$.}
\ \par 
\rm Show that $ lim_{m}\mu (\displaystyle \bigcup _{k=2}^{m}A_{kn})=\espace 
0$ and hence $ \mu (\displaystyle \bigcup _{k\geq 2}A_{kn})=\espace 0$. 
Indeed, for every $ s,t\in \NN $, $ A_{s}\bigcap A_{t}=$ $ A_{M}$ where 
$ M=$ $ LCM(s,t)$ (a kind of "a set-theoretic multiplicativity property"). 
Now, since for every sets $ A,B\subset $ $ \NN $, $ \mu (A\bigcup B)=$ 
$ \mu A$ $ +\mu B$ $ -$ $ \mu (A\bigcap B)$, we get\ \par 
\ \par 
  \centerline{ $ \mu (A_{kn}\displaystyle \bigcup A_{mn})=\espace \mu 
(A_{kn})+\espace \mu (A_{mn})\espace -\espace \mu (A_{nLCM(k,m)})=\espace 
0,\espace \forall k,m\geq 2$,}
\ \par 
\rm and by an induction argument, $ \mu (\displaystyle \bigcup _{k=2}^{m}A_{kn})=$ 
$ 0$, $ \forall m$. It follows, $ \mu (\displaystyle \bigcup _{k\geq 2}A_{kn})=\espace 
0$, and so $ a_{n}=\espace 0,\espace \forall n$. $\bull $\ \par 
\ \par 
\bf Comments. \rm A direct measure theoretic formula\ \par 
\ \par 
  \centerline{ $ \mu (\displaystyle \bigcup _{k=2}^{m}A_{kn})=\espace \displaystyle \sum 
_{2\leq k\leq m}\mu A_{kn\espace }-\espace \displaystyle \sum _{2\leq i<j\leq 
m}\mu (A_{_{i}  n}\displaystyle \bigcap A_{_{j}  n})\espace +$}
\ \par 
  \centerline{ $ +\espace \displaystyle \sum _{2\leq i<j<k\leq m}\mu (A_{_{i}  n}\displaystyle \bigcap 
A_{_{j}  n}\displaystyle \bigcap A_{_{k}  n})\espace -...\espace +(-1)^{m}\mu 
(A_{2n}\displaystyle \bigcap A_{3n}...\displaystyle \bigcap A_{mn})$\rm ,}
\ \par 
\rm also could be used in the proof. $\bull $\ \par 
\ \par 
\bf 1.8(C) Flying start of the $ f(nx)$ studies in the late 1940s (motivated 
by arithmetics). \rm By a pure co{\"\i}ncidence (or a telepathy...?), 
two first "program papers" on the dilated systems have appeared almost 
simultaneously at some 8000 km from each other. Written respectively 
by A.Wintner at Baltimore [Win1944] (submitted 1943) and N.P.Romanov 
[Rom1946] at Moscow (submitted 1944), the papers are entitled almost 
identically "\it Diophantine approximation and Hilbert's space\rm " 
versus "Gilbertovo prostranstvo i teoria chisel" (from Russian) that 
is \it "Hilbert space and number theory"\rm . (The learned borrowing 
among these papers is practically excluded - the WW-II was in full 
blast, especially in Russia...). The main goals of the projected theory 
were declared similarly: constructions of arithmetically motivated 
representation systems of the form $ f(nx)$ in Hilbert spaces, i.e. 
the studies of the properties as minimality, completeness, and forming 
a kind of a basis. The corresponding research groups included, on the 
one side of the ocean, A.Wintner, Ph.Hartman (a former PhD student 
of Wintner) and D.Bourgin, and N.Romanov and V.Ya.Kozlov, on the other.\ \par 
\espace \espace \espace We list below the subjects and problems featured 
by these groups during (conventionally) the period 1940-1950.\ \par 
\espace \it At this time (and until the very recently), the only framework 
considered was the Hilbert space setting of $ L^{2}-l^{2}$ \rm (excepting 
Haar's lemma).\ \par 
\ \par 
\bf 1.8(D) The due credit to the Fourier-Bohr transform, and V.Ya.Kozlov's 
three papers. \rm All previous settings and comments show many advantages 
of the Bohr transform language in the treatment of the geometric properties 
of dilated systems. It was often used in the literature starting with 
[Beu1945] (referred to $ Bf$ as "auxiliary Dirichlet series"), [Bou1946] 
("associated function"), [HarW1948] ("generating function"), [Koz1948b] 
("allied function"), [NGN1970], [HLS1995/1997] ("auxiliary Dirichlet 
series"), [Nik2023] ("Bohr transform"). However, its Fourier transform 
nature/origin (as a basic language for the DCP) was underlined as late 
as in [Nik2023].\ \par 
\espace \espace The last comment on this beginning period of the DCP 
is for three papers [Koz1948a], [Koz1948b], [Koz1950]. The papers appeared 
in the \it Doklady AN USSR (Comptes rendus of the Academy)\rm , so 
that they contain the statements only, no proofs were given. Shortly 
after, the author (a former PhD student of Nina Bary at Moscow) disappeared 
from the public fields being the founder of the Soviet Cryptology Academy; 
his 2nd Doctor Thesis, containing an exposition of his dilation theory 
(?), is still classified until now. Subsequently, almost all Kozlov's 
statements were justified, excepting probably an interesting theorem 
on the join completeness $ span_{L^{2}_{odd}}(D_{n}f,\espace D_{k}g:\espace 
n,k\geq 1)=\espace L^{2}_{odd}(-1,1)$ (expressed in terms of a certain 
determinant).\ \par 
\espace \espace Apart from the last not already justified theorem, 
the \it following interesting problem \rm (not solved until now; see 
also comment below) is proposed in [Koz1950]:\ \par 
\ \par 
\espace - given a number $ \theta \in (0,1]$, let $ f_{\theta }=\espace \chi 
_{(0,\theta )}$ (first, on the interval $ (0,1)$, and then extended 
to an odd 2-periodic function on $ \RR $); \it the problem is\ \par 
\ \par 
  \centerline{ to find all $ \theta $ for which $ f_{\theta }$ is $ 
D_{n}-$cyclic in $ L^{2}_{odd}$\rm .}
\ \par 
\espace \espace \rm V.Kozlov claimed the cyclicity property for $ \theta 
=\espace 1/2,\espace 2/3,\espace 1$ (the lastmentioned case was independently 
proved in [HarW1948] and [Ahi1947]), [Ahi1947b], and the non-cyclicity 
for $ \theta =\espace 1/3$ (with a neighborhood of that $\theta $). 
All these claims (as well as the noncyclicity for $ \theta =\espace 1/4$) 
were justified in [Nik2018b].\ \par 
\espace \espace A substantial progress in this problem is claimed in 
the recent preprint [DGu2026]. Namely, the authors consider even more 
general question on the dilation cyclicity in $ L^{2}_{odd}$ of indicator 
functions\ \par 
\ \par 
  \centerline{ $ f_{\tau ,\theta }=$ $ \chi _{(\tau ,\theta )}$}
\ \par 
\espace \rm where $ 0\leq \tau <\theta \leq 1$ (extended as an odd 
$ 2$-periodic function on $ \RR $). One of the principal results says 
that \it among intervals $ (\tau ,\theta )$ with rational endpoints 
there are only ten for which $ f_{\tau ,\theta }$ \rm is cyclic, namely 
\ \par 
\ \par 
  \centerline{ $ (0,1);(0,{\frac{\displaystyle 1}{\displaystyle 2}} ),\espace 
({\frac{\displaystyle 1}{\displaystyle 2}} ,1);\espace (0,{\frac{\displaystyle 2}{\displaystyle 
3}} ),({\frac{\displaystyle 1}{\displaystyle 3}} ,{\frac{\displaystyle 2}{\displaystyle 
3}} ),({\frac{\displaystyle 1}{\displaystyle 3}} ,1);$}
\ \par 
  \centerline{ $ ({\frac{\displaystyle 1}{\displaystyle 4}} ,{\frac{\displaystyle 3}{\displaystyle 
4}} );\espace ({\frac{\displaystyle 1}{\displaystyle 5}} ,{\frac{\displaystyle 3}{\displaystyle 
5}} ),\espace ({\frac{\displaystyle 2}{\displaystyle 5}} ,{\frac{\displaystyle 4}{\displaystyle 
5}} );\espace ({\frac{\displaystyle 1}{\displaystyle 6}} ,{\frac{\displaystyle 5}{\displaystyle 
6}} )$\rm .}
\ \par 
\espace \espace \rm More general functions are also considered, namely 
the indicator functions of finite unions of rational intervals. The 
principal claim is that such a function is dilation cyclic only for 
some exceptional combinations of intervals making up the union; the 
description is given in arithmetic terms. The proof depends on detailed 
number theoretic arguments; in particular, the contents of one of the 
statement depends on the (unsolved) \it Sophie Germain prime numbers 
conjecture \rm (early XIXc): there exist only finitely many primes 
$ p$ such that $ 2p+1$ is also a prime.\ \par 
\ \par 
\bf 1.8(E) Two discrepancies between the original and the Bohr transform 
settings. (1) \rm The first visible discrepancy between these settings 
appears in the Schauder bases questions, and it is caused by \it incomparable 
orderings \rm on $ \NN $ and its isomorphic associate $ \ZZ _{+}(\infty )$. 
Indeed, certain partial sums $ \displaystyle \sum _{k\in S_{n}}$ can 
be natural in the setting of $ L^{2}_{odd}(-1,1)$ and its ONB $ (Sin(\pi 
nx))_{n\geq 1}$, for example,\ \par 
\ \par 
  \centerline{ $ S_{n}=\espace \{1,2,...,n\}$,}
\ \par 
\rm but they become unwieldy in their $ H^{2}(\DD ^{\infty }_{2})\espace $equivalent 
form $ \displaystyle \sum _{\alpha \in \alpha (S_{n}  )}$, and \it vice 
versa\rm . As a consequence, for $ S_{n}=$ $ \{1,2,...,n\}$, the known 
until now results cannot catch the difference between Schauder and 
Riesz (unconditional) bases, see for example [HarW1948], [HLS1997], 
[Mit2017].\ \par 
\espace \espace To the contrary, the Bohr transform approach permits 
to distinguish these two kinds of bases: for functions $ F=\espace Bf$ 
depending on $ N$ variables only, the rectangular partial sums with\ \par 
\ \par 
  \centerline{ $ \alpha (S_{n})=\espace \{\alpha \in \ZZ _{+}^{N}:\espace 
\alpha =\espace (\alpha _{j}),\espace \vert \alpha _{j}\vert \leq \espace 
n_{j}\}$}
\ \par 
\rm converge in norm for every $ F\in H^{2}(\DD ^{N})$ if and only 
if the modulus $ \vert F\vert $ satisfies the product Muckenhoupt condition 
$ A_{2}$. See for example [Nie2013] where the detailed treatment of 
the question is based on a fundamental paper [TrV1997]. Of course, 
for this choice of $ \alpha (S_{n})$, the initial $ S_{n}$-partial 
sums are unrecognizable on $ \NN $.\ \par 
\bf (2) \rm The second difference to notice concerns the comparison 
of the weights, say, for $ l^{p}(\NN ,w_{n})$ and $ l^{p}(\ZZ _{+}(\infty 
),w_{\alpha })$. A weight of a polynomial growth/decreasing on $ \NN $, 
$ w_{n}=\espace n^{\gamma }$, $ \gamma \in \RR $, traditional for the 
Dirichlet-Bergman spaces $ l^{2}(\NN ,w_{n})$, becomes exponential 
$ w_{\alpha }=\espace p^{\alpha \gamma }$ on $ \alpha \in \ZZ _{+}(\infty 
)$ (with the usual multipower notation $ p^{\alpha }=\espace p_{1}^{\alpha _{1}}...p_{s}^{\alpha 
_{s}}$). Conversely, a polynomial weight on $ \ZZ _{+}(\infty )$, for 
example $ w_{\alpha }=\espace (1+\vert \alpha \vert )^{\gamma }$, becomes 
logarithmic $ w_{p^{\alpha }}\simeq \espace (1+\espace \vert \alpha \vert 
)^{\gamma \espace }$ on $ \NN $.\ \par 
\ \par 
  \centerline{ \bf 1.9. Further references.}
\ \par 
\espace \espace \rm As we saw above, the problems of cyclic (or weakly 
invertible) functions in one or several complex variables can be regarded 
as partial cases of the DCP in sequence spaces on $ {\Bbb N}$. These 
subjects traditionally take part of the theory of holomorphic Banach 
spaces and are treated in a lot of papers and books; quoting just a 
few, [Rud1969], [Rud1980], [Gar1981], [Nik1986], [Zhu2005], [EKMR2014] 
Ch.9. The majority of published results concerns the Hilbert space 
settings.\ \par 
\espace \espace Below, we point out several rather recent publications 
on the cyclicity phenomenon in several variables, mostly related to 
the polydiscs cases ($ \DD ^{N}_{X'}=\espace \DD ^{N}$), leaving a 
few remarks only on the (popular) theory of the Drury-Arveson-type 
spaces in the balls ($ \DD ^{N}_{X'}=$ $ \BB ^{N}$).\ \par 
\espace \espace \espace \espace Most of the known results and references 
on the \it periodic DCP \rm are gathered in comprehensive surveys [HaS2025], 
[HaSh2025] and original papers [HLS1997], [HLS1999], [Mit2017], [Nik2012], 
[Nik2018], [Nik2018b], [Nik2019], [DGN2021], [DGu2021], [DGu2026] (and 
other Dan-Guo arXiv papers). The last quoted interesting paper is commented 
in Sect. 1.8(D) above.\ \par 
\espace \espace A rather general sufficient condition for the cyclicity 
of a function $ F\in H^{2}(\DD ^{\infty }_{2})$ is given in [Nik2012], 
[Nik2018]: $ F$ is cyclic if $ F(\zeta)\not= \espace 0$ for $ \zeta\in 
\DD ^{\infty }_{2}$ and there exist $ \epsilon >0$, $ \delta >0$ such 
that $ F^{1+\epsilon }\in H^{2}(\DD ^{\infty }_{2})$ and $ 1/F^{\delta }\in 
H^{2}(\DD ^{\infty }_{2})$. In particular, functions $ F\in Hol(r\DD ^{N})$, 
$ r>1$ with $ F(\zeta)\not= $ $ 0$ ($ \zeta\in \DD ^{\infty }_{2}$) 
are cyclic. Also, functions $ F\in H^{2}(\DD ^{\infty }_{2})$ with 
$ Re(F(\zeta))\geq \espace 0$, $ F\not= \espace 0$ are cyclic. These 
and some other results were considerably improved in [DGu2021].\ \par 
\espace \espace The dilation cyclicity of $ f(z^{n})$ for certain particular 
functions $ f\in H^{2}_{0}(\DD )$ is considered in [Nik2019] and [Nik2017]; 
for instance, the (polynomial) binomials $ f=\espace z(\lambda -z)^{\gamma 
}$ ($ \lambda \in {\Bbb C},\espace \gamma =\espace 1,2,...$, as well 
as more general complex binomials with $ \gamma \in \CC $, $ \vert \lambda 
\vert >1$. In particular for $ \gamma =\espace -1$, the Cauchy kernels, 
the matter is about the Lambert functions $ {\frac{z^{n}}{\lambda -z^{n}}} 
,\espace n\geq 1$ (an important representation system in number theory). 
Some sufficient conditions for the cyclicity/noncyclicity in terms 
of $ \gamma $ and $ \lambda $ are shown (demonstrating a nonsymmetry 
in $ \lambda $ for a fixed $ \gamma $). The difficulties to treat even 
these relatively elementary cases, are discussed below in Sect. 1.9(B), 
point (3).\ \par 
\espace \espace \espace As it is already mentioned, recent publications 
in the field concern (almost exclusively) the Hilbert space cases in 
low dimensions $ N=$ $ 2,3,4$, namely, on the weighted Hardy-Dirichlet-Bergman 
spaces $ X=$ $ Bl^{2}(\ZZ _{+}^{N},w_{\alpha })$, or Drury-Arveson-type 
spaces, as defined in Section 1.6(B) above.\ \par 
\espace \espace For instance, the case of two variables $ X=$ $ Bl^{2}(\ZZ 
_{+}^{2},w_{\alpha })$ with $ w_{\alpha }=\espace (1+\alpha _{1})^{\gamma _{1}}(1+\alpha 
_{2})^{\gamma _{2}}$ is considered in [KKRS2019]. It is proved that\ \par 
\espace - \it a polynomial $ F$ is cyclic\ \par 
1) in $ X$ with $ \gamma _{1}+\gamma _{2}\leq \espace 1/2$, \rm if 
and only if $ F$ has no zeros in $ \DD ^{2}$,\ \par 
\it 2) in $ X$ \rm with $ min(\gamma _{\&},\gamma _{2})\leq \espace 1/2<\espace 
\gamma _{1}+\gamma _{2}$, if and only if $ F$ has at most finitely 
many zeros on $ \TT ^{2}$, and\ \par 
\it 3) in $ X$ with $ min(\gamma _{1},\gamma _{2})>\espace 1/2$ \rm (the 
Banach algebra case), if and only if, $ F$ has no zeros on $ \overline{\DD }^{2}$.\ \par 
\espace \espace Similar results are known for weighted Drury-Arveson 
spaces $ X=$ $ Bl^{2}(\ZZ _{+}^{N},w_{\alpha })$, $ w_{\alpha }=\espace (\alpha 
!/\vert \alpha \vert !)^{1/2}(1+\vert \alpha \vert )^{\gamma }$ in 
the ball $ \BB ^{2}$, see [KoV2022].\ \par 
\espace \espace \espace The convergence problems (pointwise and in 
a norm) for series of dilated functions $ \displaystyle \sum _{n}a_{n}f(nx)$ 
were considered mostly in the framework of ergodic theory, see for 
example, [BeW2014].\ \par 
\espace \espace The links between the DCP and the Riemann Hypothesis 
are discussed below, Sect. 1.10. The existing literature on the question 
is exhaustively surveyed in [Bal2002].\ \par 
\ \par 
\bf 1.9(B) Five particular open questions. (1) \it Problem one: \rm The 
first question of my choice is an old one, and was already mentioned 
by many authors, in particular in [Shi1974], [Nik1974], [Nik1978]. 
It is related to the settings of Subsection 1.4(A) above. The matter 
\it is that\ \par 
\espace - it is still unknown \rm whether there exists a lattice (or 
just a Banach space) $ X$ of holomorphic functions in $ \CC $ such 
that \it i) $ f\in X\espace \Rightarrow \espace zf\in X$\rm , \it ii) 
\rm the disc $ {\Bbb D}$ is its natural domain of definition, i.e.,\ \par 
\ \par 
  \centerline{ $ {\Bbb D}=\espace \Omega _{X}=:\espace \{\lambda \in {\Bbb C}:\espace 
f\longmapsto f(\lambda )\espace is\espace bounded\espace on\espace X\}$,}
\ \par 
\rm and\ \par 
\espace \it iii) a function $ f\in X$ is $ z$-cyclic \rm in $ X$ if 
and only if $ f(z)\not= \espace 0$ ($ \forall z\in {\Bbb D}$).\ \par 
\espace \espace On the other hand, it is known that there exist such 
Fr\'echet (countably normed) spaces $ X$; the simplest one is just 
the space $ Hol(\DD )$ of all holomorphic functions on $ \DD $ (with 
the topology of compact convergence).\ \par 
\bf (2) \it Problem two: \rm describe the weighted spaces $ BX=\espace Bl^{p}(\ZZ 
_{+}^{N},w_{\alpha })$ having $ \DD ^{N}_{X'}=\espace \DD ^{N}$ and 
such that every \it polynomial $ F$ \rm nonvanishing on $ \DD ^{N}$ 
is cyclic (as it is the case for $ w_{\alpha }=\espace 1,\espace \forall \alpha 
$, and any $ N$, or for $ N=\espace 1$ and any weight $ w_{\alpha }$).\ \par 
\espace \espace Several information on the question are contained in 
Sections 1.4(C) and 1.4(G) above. In particular, the property holds 
for every ISL $ X$ with $ X\espace \supset \espace l^{1}(\ZZ _{+}^{N})$ 
(for the weak $ \sigma (X,X')$ completeness, and for the norm one for 
a reflexive $ X$) but fails for the norm completeness for $ X\subset \espace 
l^{1}(\ZZ _{+}^{N})$. Several other cases are scattered in the literature, 
for instance see [Gel1997] for the Bergman spaces $ BX=\espace L^{2}_{a}(\Omega 
)$ on any Reinhardt domain $ \Omega \subset \espace \CC ^{N}$.\ \par 
\bf (3) \it Problem three: \rm suppose a polynomial $ f(z)=\espace \sum 
_{k=1}^{N}a_{k}z^{k}$, $ z\in \DD $ is given in terms of its (Fourier-Taylor) 
coefficients $ a_{k}$. How one can recognize that its Bohr transform 
$ Bf(\zeta)$ does not vanish in $ \DD ^{N\espace }$?\ \par 
\espace \espace Some information about that (for special "free polynomials") 
is contained in Section 2 below. Several specific examples, including 
the binomials $ f(z)=\espace z(\lambda -z)^{\nu }$, $ \nu \in \NN $, 
are considered in [Nik2017].\ \par 
\bf (4) \it Problem four: \rm Let a function $ F\in H^{2}(\DD ^{N})$ 
be invertible in that space: $ 1/F\in H^{2}(\DD ^{N})$.\ \par 
\espace - \it Would it imply that $ F$ is cyclic (weakly invertible), 
\rm i.e. $ clos_{H^{2}}\Big (pF:\espace p\espace runs\espace over\espace all\espace 
polynomials\Big )=\espace H^{2}(\DD ^{N})$ ?\ \par 
\espace \espace In one variable setting ($ N=\espace 1$), the question 
has, of course, the positive answer but for the classical Bergman space\ \par 
\ \par 
  \centerline{ $ X=H^{2}(\DD ,1)=\espace \Big \{F=\espace \displaystyle \sum _{k\geq 
0}\hat F(k)z^{k}:\espace \displaystyle \int _{\DD }\Big \vert F(z)\Big \vert 
^{2}dxdy=\espace \pi \displaystyle \sum _{k\geq 0}\Big \vert \hat F(k)\Big \vert 
^{2}/(k+1)<\espace \infty \Big \}$,}
\ \par 
\rm the answer is already negative, see [BoH1997]. In two variables 
$ N=\espace 2$, the answer is "yes" for the Drury-Arveson space $ X$ 
in the ball $ \BB ^{2}$, $ X=\espace Bl^{2}(\ZZ _{+}^{2},w_{\alpha })$, 
$ w_{\alpha }=\espace (\alpha !/\vert \alpha \vert !)^{1/2}$ (see [RiS2016]), 
as well as \it for the case of a polynomial $ F$ \rm in any space $ 
BX$, $ X=\espace X(\ZZ _{+}^{N})$ being an ISL (simply because a polynomial 
is always a multiplier of $ BX$, so that $ p_{n}\longrightarrow \espace {\frac{1}{F}} 
$ implies $ p_{n}F\longrightarrow \espace 1\in E_{F}$).\ \par 
\bf (5) \it Problem five: \rm Let $ p_{j}$, $ j=1,...,m$ be polynomials 
in $ H^{2}(\DD ^{N})$ with no joint zeros in $ \DD ^{N}$,\ \par 
\ \par 
  \centerline{ $ \displaystyle \sum _{j}\Big \vert p_{j}(\zeta)\Big \vert >\espace 
0,\espace \forall \zeta\in \DD ^{N}$;}
\ \par 
\espace \it Does it imply that $ p_{j}$ generate the whole space, i.e.\ \par 
  \centerline{ $ H^{2}(\DD ^{N})=\espace E_{(p_{j}  )}=:\espace span_{H^{2}}(p_{j}f:\espace 
1\leq j\leq m;\espace f\espace runs\espace over\espace all\espace polynomials)\espace 
?$}
\ \par 
\espace \espace \rm For $ N=\espace 1$, the answer is "yes", and not 
only for $ H^{2}(\DD )$, but for any Banach space $ X$ considered in 
1.4(C) above. \it Indeed, \rm writing every $ p_{j}$ in the form $ p_{j}(z)=\espace 
c\prod (z-a_{k})\cdot \prod (z-b_{i})$ where $ \vert a_{k}\vert <1,\espace 
\vert b_{i}\vert \geq \espace 1$, and using the reasoning from 1.4(C) 
we can successively eliminate all factors $ z-b_{i}$ and get $ P_{j}(z)=:\espace 
c\prod (z-a_{k})\in E_{(p_{j}  )}$; since the family $ \{P_{j}\}$ has 
no common zeros in $ \CC $, one can apply the Hilbert Nullstellensatz 
which implies the exist\sl e\rm nce of polynomials $ Q_{j}$ such that 
$ \sum _{j}Q_{j}P_{j}=\espace 1$. Consequently, $ 1\in E_{(p_{j}  )}$ 
and $ E_{(p_{j}  )}=\espace X$. $ \bull $\ \par 
\espace For $ N>\espace 1$, it is not clear how one can use the existing 
several variables versions of the Nullestellensatz.\ \par 
\espace For the partial case $ X=\espace H^{2}(\DD )$ the claim also 
follows from Beurling's description of the invariant subspaces of $ 
H^{2}(\DD )$.\ \par 
\ \par 
\ \par 
\espace \espace In the last subsection of this survey we discuss the 
links of the DCP in its original form (I) to the Riemann Hypothesis 
(RH).\ \par 
\ \par 
  \centerline{ \bf 1.10. Allusions to the RH.}
\ \par 
\espace \espace \rm For various approximation approaches to the (RH), 
including the generaal DCP, we refer to the comprehensive survey [Bal2002]. 
Below, we focus on the DCP only, and shortly describe the principal 
path of the developments.\ \par 
\ \par 
\bf 1.10(A) The general DCP and the (RH): \rm As it is already mentioned, 
the Riemann Hypothesis is related to the general Dilation Completeness 
Problem consisting in searching for functions $ f\in L^{2}_{loc}[0,\infty 
)$ such that\ \par 
\ \par 
  \centerline{ $ E_{f}=:\espace span_{L^{2}  (0,1)}\Big (D_{n}f\Big \vert (0,1):\espace 
n=1,2,3,...\Big )=\espace L^{2}(0,1)$,}
\ \par 
\rm where $ D_{n}f(x)=\espace f(nx)$. For the moment, there are no 
techniques or/and results treating the problem in such generality. 
In particular, there is currently no known any harmonic analysis approach 
to that problem because the mappings $ f\longmapsto \espace f(nx)\Big \vert (0,1)$ 
do not form a semigroup action on a function $ f$.\ \par 
\espace \espace A similar discouraging remark is still true for dilation 
cyclicity on the whole space $ L^{2}(0,\infty )$, so for the property\ \par 
\ \par 
  \centerline{ $ span_{L^{2}  (\RR _{+}  )}\Big (D_{n}f:$ $ n=1,2,3,...\Big )=$ 
$ L^{2}(\RR _{+})$}
\ \par 
\espace \rm (or, more general, for a description of $ D_{n}$-invariant 
subspaces in $ L^{2}(\RR _{+})$): indeed, after the unitary map $ L^{2}(0,\infty 
)\longrightarrow \espace L^{2}(\RR )$ given by $ g(x)=\espace e^{-x/2}f(e^{-x})$, 
$ f\in L^{2}(0,\infty )$, the dilation cyclicity becomes the cyclicity 
in $ L^{2}(\RR )$ \it for a nonclassical (infinitely generated) semigroup 
of translations $ g\longmapsto \espace g(x-log(n))$ \rm for which there 
are still no appropriate techniques to employ.\ \par 
\ \par 
\bf 1.10(B) From B.Nyman to L.Baez-Duarte: \rm The following result 
from B.Nyman's thesis is basic for our subject.\ \par 
\ \par 
\bf Theorem ([Nym1950]). \it The (RH) is equivalent to the property\ \par 
\ \par 
  \centerline{ $ 1\in clos_{L^{2}  (0,1)}L_{1}$\rm , where}
\ \par 
  \centerline{ $ L_{1}=:\Big \{\displaystyle \sum a_{\lambda }D_{\lambda }\rho 
\Big \vert (0,1):finite$ $ sums,\lambda >$ $ 1,with$ $ \displaystyle \sum {\frac{\displaystyle 
a_{\lambda }}{\displaystyle \lambda }} =0\Big \}$\rm ,}
\ \par 
\it where $ D_{\lambda }F(x)=\espace F(\lambda x)$, $ \lambda >$, and 
$ \rho $ stands for the fractional part of $ 1/x$:\ \par 
\ \par 
  \centerline{ $ \rho (x)=$ $ \{{\frac{1}{x}} \}=\espace {\frac{1}{x}} 
-[{\frac{1}{x}} ]$\rm , $ x>0$.}
\ \par 
\it (the above inclusion implies already that the mentioned $ clos(L_{1})$, 
in fact, is equal to $ L^{2}(0,1)$ since it is $ D_{\lambda }$-invariant).\ \par 
\espace \espace \rm The proof is based on the Beurling description 
of the shift invariant subspaces of $ H^{2}(\DD )$, see for example 
[Nik2019].\ \par 
\ \par 
\espace \espace In fact, the approximation property of the Theorem, 
referred below as (1), is equivalent to two more slightly different 
forms:\ \par 
\ \par 
\espace (2) $ 1\in span_{L^{2}  (0,1)}\Big (D_{\lambda }\rho \Big \vert (0,1):$ 
$ \lambda >\espace 1\Big )$;
\ \par 
\espace \rm (3) $ 1\in span_{L^{2}  (0,1)}\Big (D_{\lambda }\rho -{\frac{\displaystyle 
\rho (x)}{\displaystyle \lambda }} \Big \vert (0,1):$ $ \lambda >$ 
$ 1\Big )$.
\ \par 
\espace \espace \rm Indeed, obviously (1) $ \Rightarrow $ (2); conversely, 
(2) $ \Rightarrow $ (1) since under (2), the linear hull $ L_{2}$ of 
$ D_{\lambda }\rho ,\espace \lambda >1$ is dense in $ L^{2}(0,1)$, 
and so the functional $ \varphi (f)=\espace f(1_{-})$ is discontinuous 
on $ L_{2}$, which implies that $ \{f\in L_{2}:\espace \varphi (f)=\espace 
0\}=\espace L_{1}$ is also dense.\ \par 
\espace \espace For the equivalence (1) $ \Leftrightarrow $ (3), denote 
$ L_{3}$ the liner hull of differences from (3); then, for $ f\in L_{1}$ 
we have $ f=\espace \displaystyle \sum a_{\lambda }D_{\lambda }\rho =\espace 
\displaystyle \sum a_{\lambda }(D_{\lambda }\rho -{\frac{\rho }{\lambda }} 
)\in \espace L_{3}$, so that $ L_{1\espace }\subset \espace L_{3}$. 
Conversely, the closure $ closL_{1}$ contains all linear combinations 
$ \displaystyle \sum a_{\lambda }D_{\lambda }\rho $ with $ \lambda \geq 
\espace 1$ (since $ lim_{\lambda \downarrow 1}\Vert D_{\lambda }\rho \espace 
-\espace \rho \Vert _{2}=\espace 0$) and $ \displaystyle \sum _{\lambda \geq 
1}{\frac{\displaystyle a_{\lambda }}{\displaystyle \lambda }} =\espace 0$, 
so that $ L_{3}\subset \espace closL_{1}$, and finally $ closL_{1}=\espace 
closL_{3}.\espace \bull $\ \par 
\ \par 
\espace \espace Much later, L.Baez-Duarte [Bae2003] showed that in 
Nyman's \it approximation equivalences, it suffices to use the integer 
dilations only\rm , and proved the following.\ \par 
\ \par 
\bf Theorem ([Bae2003]). \it The (RH) is equivalent to the inclusion\ \par 
\ \par 
  \centerline{ $ 1\in E_{\rho }$\rm .}
\ \par 
\espace \espace \espace \rm It could be remarked that in this statement, 
one can easily replace the approximation on $ (0,1)$ with the entire 
$ \RR _{+}=\espace (0,\infty )$, as follows,\ \par 
\ \par 
  \centerline{ $ \chi _{(0,1)}\in span_{L^{2}  (\RR _{+}  )}\Big (D_{n}\rho 
:\espace n\in \NN \Big )$.}
\ \par 
\espace \espace \rm In fact, the latter result was suggested by preceding 
Vasyunin's observations [Vas1995]. V.Vasyunin started with the above 
equivalent form (3) of Nyman's theorem, and noticed that\ \par 
\ \par 
  \centerline{ $ -\Big (\rho (nx)-{\frac{\displaystyle \rho (x)}{\displaystyle n}} 
)=\espace [{\frac{1}{nx}} ]\espace -\espace {\frac{1}{n}} [{\frac{1}{x}} 
]=:\espace e_{n}(x),$}
\ \par 
$ n=\espace 2,3,...$ \rm ($ e_{1}=\espace 0$), so that one can deal 
with the step functions $ e_{n}$ only. Next, he proved that \it the 
system $ (e_{n})_{n\geq 2}$ is minimal in $ L^{2}(0,1)$ \rm and explicitly 
found a biorthogonal $ \varphi _{n}$, $ (e_{n},\varphi _{k})_{L^{2\espace 
}}=\espace \delta _{n,k}$ (using the M\"obius inversion formula; see 
also comments in Sect 1.8(A), 1.8(D) above). Finally, he computed the 
coefficients of the function $ 1 $ for its "biorthogonal Fourier 
series": $ (1,\varphi _{n})_{L^{2}}=\espace \mu (n)$ where $ \mu (n)$ 
stands for the \it M\"obius function \rm (by definition, $ \mu (1)=\espace 
1$ and $ \mu (p)=\espace -1$, $ \mu (p^{2})=\espace 0$ for every prime 
$ p\geq 2$, and then $ \mu $ extends to $ \NN $ by multiplicativity). 
Taking into account the known fact that the series\ \par 
\ \par 
  \centerline{ $ \displaystyle \sum _{n\geq 2}(1,\varphi _{n})e_{n}=\espace 
\sum _{n\geq 2}\mu (n)e_{n}$}
\ \par 
\it converges pointwise to $ 1$ on $ (0,1)$\rm , Vasyunin concluded 
that if the above biorthogonal series converges in $ L^{2}(0,1)$ (or 
is summable with a convenient summation method), its sum is $ 1$ which 
implies the (RH).\ \par 
\espace \espace However, the presented in [Vas1995] numerical experiences 
suggested the $ L^{2}$ divergence of the series in question, which 
was justified later on by L.Baez-Duarte (see [Bal2002] for comments 
on the story).\ \par 
\espace \espace In [Bae2003], the author continued these efforts and 
showed that \it under the Riemann Hypothesis \rm (in its Lindel\"of 
form) the above series is $ L^{2}$-summable with a kind of Abel summation 
method, and so that "(RH) $ \Leftrightarrow \espace 1\in E_{\rho }$" 
(making use the Nyman's equivalence).\ \par 
\espace \espace But this is not the end of the story of approximation 
theory approach to the (RH).\ \par 
\ \par 
\bf 1.10(C) The M\"untz transform and formula: \rm In 1922, H.M\"untz 
has discovered a very useful formula (see [Mun1922] and also the monograph 
[Tit1951], Sect. II.11) linking the $ \zeta$-function with an "arbitrary 
function" on $ \RR _{+}=\espace (0,\infty )$ via the Mellin transform 
(Fourier transform for multiplicative group $ \RR _{+}$). The Mellin 
transform is defined by\ \par 
\ \par 
  \centerline{ $ {\cal M}(f)(s)=\espace \displaystyle \int _{\RR _{+}}x^{s}f(x){\frac{\displaystyle 
dx}{\displaystyle x}} $}
\ \par 
\rm for every $ s\in \CC $ where the integral converges. The following 
map $ P$ is often called \it the M\"untz transform\rm ,\ \par 
\ \par 
  \centerline{ $ Pf(x)=\espace \displaystyle \sum _{k\geq 1}f(kx)\espace -\espace 
{\frac{\displaystyle 1}{\displaystyle x}} \displaystyle \int _{\RR _{+}}f(x)dx$, 
$ x>0$,}
\ \par 
\rm whereas $ xPf(x)$ is known as \it the Euler difference \rm (observe 
that for a compactly supported Riemann integrable function $ f$, $ lim_{x\longrightarrow 
0}xPf(x)=\espace 0$).\ \par 
\espace \espace Notice that in particular $ P\chi _{(0,1)}(x)=\espace [{\frac{1}{x}} 
]\espace -\espace {\frac{1}{x}} =\espace -\espace \{{\frac{1}{x}} \}$, 
$ x>0$.\ \par 
\espace \espace H.M\"untz proved that\ \par 
\ \par 
  \centerline{ $ {\cal M}(Pf)(s)=\espace \zeta(s){\cal M}(f)(s)$, $ 
0<Re(s)<1$,}
\ \par 
\rm for every compactly supported function $ f$ satisfying certain 
smallness conditions at $ \infty $ and some smoothness on finite intervals. 
The proof is essentially a term-by-term integration, especially in 
the case when the mean value term from the definition of $ Pf$ is zero, 
see for example [Tit1951]. It is noticed in [Mun1922], [Tit1951] that 
many of the most useful identities with the $ \zeta$-function are partial 
cases of the M\"untz formula.\ \par 
\ \par 
\bf 1.10(D) L.Baez-Duarte's generalized Nyman's criterion: \rm Using 
the above M\"untz formula, L.B\'aez-Duarte proved [Bae2005] the following 
theorem. Instead of the single "test function" $ f=\espace \chi _{(0,1)}$ 
in the Nyman statement, his "generalized Nyman criterion" deals with 
a rather large \it class of test functions $ f$ \rm on $ \RR $$_{\rm +}$, 
which he calls "good". In particular, it contains the \it class $ G$ 
\rm consisting of \it step functions and $ C^{1}$ functions with a 
compact support.\ \par 
\espace \espace \espace \rm Recall that $ Z(F)$ denotes the set of 
zeros $ s$, $ F(s)=\espace 0$, of a function $ F$ defined in the strip 
$ 1/2<\espace {\rm Re(s)<\espace 1}.$ \ \par 
\ \par 
\bf Theorem ([Bae2005]). \it Let $ f\in G$ be a good function.\ \par 
(1) (RH) $ \Rightarrow \espace f\in E_{Pf}=:\espace span_{L^{2}  (\RR 
_{+}  )}(D_{n}Pf:\espace n=1,2,...)$.\ \par 
(2) $ f\in E_{Pf\espace }\Rightarrow \espace Z({\goth Z})\espace \subset \espace 
Z({\cal M}f)$, where $ {\goth Z}$ stands for the zeta function.\ \par 
\espace \espace In particular, if $ Z({\cal M}f)=\espace \emptyset$, 
$ (RH)\espace \Leftrightarrow \espace f\in E_{Pf}$.\ \par 
\ \par 
\espace \espace \espace \rm Of course, the initial Nyman criterion 
1.10(B) is contained here with $ f=\espace \chi _{(0,1)}$, $ {\cal M}\chi 
(s)=\espace {\frac{1}{s}} \not= \espace 0$.\ \par 
\ \par 
\bf Outline of the proof. \rm As a preliminary step, define a convolution-type 
mapping $ T_{F}$ by\ \par 
\ \par 
  \centerline{ $ T_{F}G(x)=\espace \displaystyle \int _{\RR _{+}}G(xt^{-1})F(t)dt=\espace 
G\otimes (tF(t))(x)$,}
\ \par 
\rm where $\otimes $ stands for the convolution on the multiplicative 
group $ \RR _{+},{\frac{dt}{t}} $. For a smooth function $ f$, $ T_{f'}\chi 
_{(0,1)}=\espace -f$ (direct integration), and $ T_{f'}\rho (x)=\espace Pf(x)$ 
(integration by parts for each $ \int _{kx}^{(k+1)x}$, $ x>0$). \ \par 
\espace \espace \bf Proof of (1). \rm By the theorem from 1.10(B) above, 
(RH) implies\ \par 
\ \par 
  \centerline{ $ \chi _{(0,1)}\in span_{L^{2}  (\RR _{+}  )}\Big (D_{n}\rho 
:$ $ n\in \NN \Big )$,}
\ \par 
\espace \rm so that there exist finite linear combinations \ \par 
\ \par 
  \centerline{ $ h_{n}=\espace \sum _{k}a_{k,n}D_{k}\rho $}
\ \par 
\rm such that $ lim_{n}\Vert h_{n}+\espace \chi _{(0,1)}\Vert _{2}=\espace 
0$. Applying $ T_{f'}$ and using that $ T_{f'}D_{k}=\espace D_{k}T_{f'}$ 
(convolutions commute with the translations) and $ T_{f'}\rho =\espace Pf$, 
we obtain a sequence $ H_{n}=$ $ \sum _{k}a_{k,n}D_{k}Pf$ converging 
to $ f$ ($ P_{f'}$ is bounded on $ L^{2}$ for smooth good functions). 
This shows $ f\in E_{Pf}$.\ \par 
\espace \espace For the step functions from $ G$, the reasoning can 
be adapted.\ \par 
\espace \espace \bf Proof of (2). \rm Let $ 1/2<\espace Re(s)<\espace 1$ 
and $ \zeta(s)=\espace 0$. and suppose some linear combinations $ H_{n}=$ 
$ \sum _{k}a_{k,n}D_{k}Pf$ converge to $ f$. By the M\"untz formula 
from 1.10(C), \ \par 
\ \par 
  \centerline{ $ {\cal M}(D_{k}Pf)(s)=$ $ {\frac{\displaystyle 1}{\displaystyle k^{s}}} 
{\cal M}(Pf)(s)=\espace {\frac{\displaystyle 1}{\displaystyle k^{s}}} 
\zeta(s){\cal M}(f)(s)$,}
\ \par 
\rm and so we have $ {\cal M}H_{n}(s)=\espace 0$, $ \forall n$. Passing 
to the limit, we get $ {\cal M}(f)(s)=\espace 0$. (Condition $ 1/2<\espace 
Re(s)<\espace 1$ is used to justify the passages to the limit). $ \bull 
$\ \par 
\ \par 
\bf 1.10(E) The missing link. \rm As it is explained in Sect.1.1(A) 
and 1.10(A) above, the known approximation approaches to the (RH) don't 
fit into the (periodic) DCP setting (where the harmonic analysis tools 
are already extensively developed).\ \par 
\espace \espace So it looks rather natural to ask \it whether there 
exists an equivalent form of the (RH) as a cyclicity problem for a 
semigroup $ D_{n}$, $ n\in \NN $ transforming a Hilbert space ONB $ 
(e_{k})_{k\geq 1}$ following the rule $ D_{n}e_{k}=\espace e_{nk}$ 
?\ \par 
\ \par 
  \centerline{ \bf Section 2. Free polynomials:}
\ \par 
  \centerline{ \bf the case where the Beurling necessary condition 
is also sufficient.}
\ \par 
\espace \espace \rm In this section, we consider a class of \bf ISLs 
$ X$ \rm of the Hardy-Bergman type such that\ \par 
\ \par 
  \centerline{ $ \DD ^{N}_{X'}=\espace \DD ^{N\espace }$ for every 
$ N\geq 1$.}
\ \par 
\espace \espace \rm In particular, all $ X=\espace l^{p}(\NN ,w_{n})$ 
with $ p>1$ and $ sup_{n}w_{n}<\infty $, or $ p=1$ and $ lim_{n}w_{n}=\espace 
0$, satisfy the last condition (see 1.6(B) above). Then we introduce 
a new class of polynomials, called "free polynomials" for which the 
Beurling-type necessary condition is also sufficient for their cyclicity.\ \par 
\espace \espace We start with the following observation from [Nik2023].\ \par 
\ \par 
\bf 2.1. Lemma. \it Let $ F\in BX$, where $ X=$ $ X(\ZZ _{+}(\infty ))$ 
stands any ISL containing $ l^{1}({\Bbb Z}_{+}(\infty ))$ and such 
that $ \DD ^{N}_{X'}=$ $ \DD ^{N},$ $ \forall N\geq 1$. The following 
"free term domination condition"\ \par 
\ \par 
\ \par 
  \centerline{ $ \vert \hat F(0)\vert \geq $ $ \sum _{\alpha \in {\Bbb Z}_{+}  (\infty 
),\alpha \not= 0}\vert \hat F(\alpha )\vert $, $ \hat F(0)\not= \espace 0$,}
\ \par 
\it implies the $ \sigma (X,X')$-cyclicity of $ F$ in $ BX$.\ \par 
\espace \espace (Recall that the $ \sigma -$cyclicity co{\"\i}ncides 
with the norm cyclicity if $ X'=\espace X^{*}$.)\ \par 
\ \par 
\espace \espace \bf Proof. \rm Let $ W=\espace Bl^{1}(\ZZ _{+}(\infty ))$ 
be \it the Wiener algebra \rm of the multidisc $ \overline{\DD }^{\infty }$. 
Multiplying by a constant, we can suppose that $ \hat F(0)=\espace 1$. 
Let $ 0<r<1$ and $ F_{r}=\espace 1+\espace r(F-1)$, $ 0<r<1.$ Then 
$ 1/F_{r}\in W$, and\ \par 
\ \par 
  \centerline{ $ {\frac{\displaystyle F}{\displaystyle F_{r}}} =\espace 1+\espace 
{\frac{\displaystyle F-F_{r}}{\displaystyle F_{r}}} $.}
\ \par 
\rm Moreover, $ \Vert F-F_{r}\Vert _{W}=\espace (1-r)\sum _{\alpha \in 
{\Bbb Z}_{+}  (\infty ),\alpha \not= 0}\vert \hat F(\alpha )\vert \leq 
\espace 1-r$\it , \rm and $ \Vert r(F-1)\Vert _{W}\leq $ $ r<$ $ 1$\it .\ \par 
\espace \espace \rm Hence,\ \par 
\ \par 
  \centerline{ $ \Big \Vert 1/F_{r}\Big \Vert _{W}=\espace \Big \Vert \displaystyle \sum 
_{k\geq 0}(r(F-1))^{k}\Big \Vert _{W}\leq \espace {\frac{\displaystyle 1}{\displaystyle 
1-r}} $, }
\rm and\ \par 
\ \par 
  \centerline{ $ \Big \Vert {\frac{\displaystyle F}{\displaystyle F_{r}}} 
\Big \Vert _{W}\leq $ $ 1+$ $ \Big \Vert (F-F_{r}){\frac{\displaystyle 1}{\displaystyle 
F_{r}}} \Big \Vert _{W}\leq $ $ 2$ \it ($ 0<r<1$)\rm .}
\ \par 
\rm Moreover, since $ F/F_{r}\in E_{F}^{W}\subset \espace E_{F}^{BX}$ 
( $ 1/F_{r}$ is a $ W$-norm limit of polynomials), and $ lim_{r\longrightarrow 1}{\frac{\displaystyle 
F(\zeta)}{\displaystyle F_{r}(\zeta)}} =\espace 1$, $ \forall \zeta\in 
\DD _{X'}^{\infty }$, we get $ 1=\espace (\sigma )lim_{r\longrightarrow 1}{\frac{F}{F_{r}}} 
\in E^{BX}_{F}$ where, as usual,\ \par 
\ \par 
  \centerline{ $ E^{BX}_{F}=\espace clos_{\sigma (X,X')}\Big \{pF:\espace 
p\espace runs\espace over\espace all\espace polynomials\Big \}$}
\ \par 
\rm (indeed, it suffices to notice that the norm boundedness of a sequence 
$ (G_{n})\subset \espace X$ and pointwise convergence imply the convergence 
of Fourier-Taylor coefficients $ \hat G_{n}(\alpha )$ what follows 
from regarding the restrictions $ G_{n}\vert D^{N}_{X'}$, $ \forall N$). 
The same arguments for $ \sigma (l^{1},c_{0})$ convergence in the case 
$ X=\espace W=\espace Bl^{1}$. It follows, $ E_{F}^{BX}=\espace BX$, 
and so $ F$ is $ \sigma (X,X')$-cyclic. $ \bull $\ \par 
\ \par 
\bf 2.2. Definition. \rm A polynomial $ F\in {\PP}(\CC ^{N})$ is called 
\it free \rm if the image $ F(\DD ^{N})$ is the disc centered at $ F(0)=\espace 
\hat F(0)$ and of the maximal possible radius,\ \par 
\ \par 
  \centerline{ $ F(\DD ^{N})=\espace \DD ^{N}(\hat F(0),R),\espace R=\espace 
\Big \Vert F-\hat F(0)\Big \Vert _{W};$ \bf or $ F(\DD ^{N})=\hat F(0)\espace 
+\espace R\cdot \DD ^{N}$\rm .}
\ \par 
\bf 2.3. Theorem. \it Let $ F=\espace \displaystyle \prod F_{j}$ be 
a (finite) product of free polynomials $ F_{j}$, $ F_{j}\in {\PP}(\CC 
^{N})$, and $ X=\espace X(\ZZ _{+}(\infty ))$ is an \bf ISL \it containing 
$ l^{1}(\ZZ _{+}(\infty ))$ and $ \DD ^{N}_{X'}=$ $ \DD ^{N},$ $ \forall N\geq 
1$. Then\ \par 
\ \par 
\espace \espace \espace \espace $ F\espace is\espace $$\sigma $(X,X')-cyclic 
in $ BX$ $ \Leftrightarrow $ $ F(\zeta)\espace \not= \espace 0,\espace \forall 
\zeta\in D^{N}_{X'}$.\ \par 
\ \par 
\espace \espace \bf Proof. \rm The necessity claim is the Beurling 
lemma. For the sufficiency, for every $ j$, $ 0\not\in F_{j}(\DD )$ 
and so that $ \Big \vert \hat F_{j}(0)\Big \vert \geq \espace \Big \Vert F_{j}-\hat 
F_{j}(0)\Big \Vert _{W}$. By Lemma 2.1, $ F_{j}$ is $ \sigma -$cyclic 
for every $ j$. Taking $ p_{n}\in {\PP}(\CC ^{N})$ such that $ (\sigma )lim_{n}(p_{n}F_{1})=\espace 
1$, we get $ (\sigma )lim_{n}(p_{n}F-\espace \prod _{j>1}F_{j})=$ $ 
0$ (since the sequence $ (p_{n}F_{1})_{n\geq 1}$ is norm bounded, and 
every polynomial $ p$ is a multiplier on an \bf ISL\rm ; in particular, 
the mapping $ h\longmapsto \espace hp$, $ p=\espace \prod _{j>1}F_{j}$ 
is continuous on $ BX$), and so $ \displaystyle \prod _{j>1}F_{j}\in E_{F}^{BX}$ 
. Continuing with $ F_{j},\espace j>1$, we arrive at $ 1\in E^{BX}_{F}$. 
$ \bull $\ \par 
\ \par 
\espace \bf Comments. \rm (1) If $ X'=\espace X^{*}$ (in particular 
if $ X$ is reflexive), we get also the norm cyclicity. Notice also 
that Theorem 2.3 is still true for any product of functions $ F_{j}$ 
with dominating free terms (under convenient convergence conditions), 
see [Nik2023].\ \par 
\espace (2) It is clear that $ F$ is free iff its part $ F-\hat F(0)$ 
without the constant term is.\ \par 
(\it 3\rm ) Using the products of free polynomials gives much more 
examples of cyclicity than just a single free polynomial. \it Indeed, 
the product of free polynomials need NOT be free:\ \par 
\espace \rm a) Example with $ \hat F(0)\espace \not= \espace 0$: $ F=\espace 
(1+z_{1})(1+z_{2})=\espace 1+\espace z_{1}+z_{2}+z_{1}z_{2}$ on $ \DD 
^{2}$ is not free in $ \DD ^{2}$ because $ \Vert F-1\Vert _{W}=\espace 3$ 
but $ -3\not\in (F-1)(\overline{\DD }^{2})$.\ \par 
\espace b) Example with zero constant terms: if $ F(z_{1},z_{2})=\espace (z_{1}+z_{2})(z_{1}-2z_{2})=\espace 
z_{1}^{2}-\espace z_{1}z_{2}-\espace 2z_{2}^{2}$ is free in $ \DD ^{2}$, 
then there exist $ \vert z_{j}\vert \leq \espace 1$ such that $ F(z_{1},z_{2})=\espace 
4$ ($ \Vert F\Vert _{W}=\espace 4$), and so we need to have $ z_{1}^{2}=\espace 
1$, $ z_{1}z_{2}=\espace -1$, $ z_{2}^{2}=\espace -1$ which is impossible.\ \par 
\espace On the other hand, as it is easy to see, the polynomials $ z_{1\espace 
}+\espace z_{2}$, $ z_{1\espace }-\espace 2z_{2}$ are free. $ \bull $\ \par 
(4) \it Powers of a free polynomial with zero constant term are free: 
\rm Indeed, if $ F$ is free and $ \hat F(0)=\espace 0$, then $ \Big \Vert F\Big \Vert 
_{W}=\espace \Big \Vert F\Big \Vert _{H^{\infty }}$ and so, for every 
$ k\geq 1$, $ \Big \Vert F\Big \Vert ^{k}_{H^{\infty }}=\espace \Big \Vert F^{k}\Big \Vert 
_{H^{\infty }}\leq \espace \Big \Vert F^{k}\Big \Vert _{W}\leq \espace \Big \Vert 
F\Big \Vert ^{k}_{W}=\espace \Big \Vert F\Big \Vert ^{k}_{H^{\infty }}$, 
so that $ \Big \Vert F^{k}\Big \Vert _{W}=\espace $ $ \Big \Vert F\Big \Vert 
^{k}_{W}$; on the other hand, $ F^{k}(\DD ^{N})=\espace \{\lambda ^{k}:\espace 
\lambda \in F(\DD ^{N})\}=\espace \Vert F\Vert ^{k}_{W}\DD $. So, $ 
F^{k}$ is free. $ \bull $\ \par 
(5) \it The only free polynomials in one variable are monomials $ F(z)=\espace 
az^{k}$\rm : Indeed, if $ F(z)\espace =\espace \sum _{j\in \sigma }a_{j}z^{j}$ 
($ a_{j}\not= \espace 0,\espace \forall j$) is free and so $ \Big \Vert F\Big \Vert 
_{W}=\Big \Vert F\Big \Vert _{H^{\infty }}=\espace 1$ (for a normalization), 
there exists a point $ z\in \TT $ such that $ \sum _{j\in \sigma }a_{j}z^{j}=\espace 
\lambda $, $ \vert \lambda \vert =\espace 1$, so that $ \sum _{j\in \sigma 
}\overline{\lambda }a_{j}z^{j}=$ $ 1$. It implies that all $ \overline{\lambda }a_{j}z^{j}$ 
are real and non-negative, and further - supposing that the set of 
indices $ \sigma $ contains more that one element - we obtain $ \vert \sum 
_{j\in \sigma }\overline{\lambda }a_{j}z^{j}\zeta^{j}\vert <\espace 1$ 
for every $ \zeta\in \TT \backslash \{1\}$ excepting maybe a finite 
subset of $ \TT $. Consequently, if $ F$ is not a monomial, $ F(\TT )$ 
is a closed curve inside $ \overline{\DD }$ (touching $ \TT $ at most 
in finite points), and hence $ F(\DD )\not= \espace \DD $. $ \bull $\ \par 
\espace \espace \bf Remark. \rm The claim, of course, also follows 
from the inner-outer factorization of $ F$.\ \par 
\ \par 
\espace \espace Now, we establish a link between free polynomials $ 
F$ and their \it Fourier spectrum\ \par 
\ \par 
  \centerline{ $ \sigma (F)=:\espace \Big \{\alpha \in \ZZ _{+}^{N}:\espace 
\hat F(\alpha )\espace \not= \espace 0\Big \}$\rm .}
\ \par 
\rm Ordering $ \sigma (F)$ in a sequence $ \sigma (F)=\espace \{\alpha _{1},...,\alpha 
_{m}\}$ we can write $ F=\espace \sum _{k=1}^{m}c_{k}\zeta^{\alpha _{k}},$ 
$ c_{k}\not= \espace 0$, where (of course) $ \alpha _{i}\not= \espace \alpha 
_{j}$ for $ i\not= \espace j$.\ \par 
\espace \espace The description below, in particular, implies that, 
in a sense, the majority of polynomials in $ \CC ^{N}$ are free, as 
$ N\longrightarrow \infty $ (see Remark 2.7 below).\ \par 
\ \par 
\bf 2.4. Free Fourier spectra. \rm Let $ \sigma \subset \espace \ZZ _{+}^{N}$ 
be a finite set of multiindices. \it We say that $ \sigma $ is a free 
Fourier spectrum \rm if any polynomial $ F$ having $ \sigma (F)\subset \espace 
\sigma $ is free.\ \par 
\espace \espace The following gives a characterization of free spectra.\ \par 
\ \par 
\bf 2.5. Theorem. \it Let $ \sigma \subset \espace \ZZ _{+}^{N}$ be 
a finite set of multiindices, $ m=\espace \#(\sigma )$, $ \sigma =\espace 
\{\alpha _{1},...,\alpha _{m}\}$, $ \alpha _{k}=\espace (\alpha _{k,1},...,\alpha 
_{k,N})$ and $ \alpha _{k\espace }\not= \espace 0$. Let $ A=\espace A(\sigma 
)=\espace (\alpha _{k,j}:\espace 1\leq k\leq m,\espace 1\leq j\leq N)$ 
be the associated $ m\times N$ matrix. The following are equivalent:\ \par 
\ \par 
(1) $ m\leq N$ and $ rank(A)=\espace m$.\ \par 
(2) $\sigma $ is a free spectrum.\ \par 
\ \par 
\espace \espace \bf Proof. \rm (1) $ \Rightarrow $ (2). Let $ F=\espace \displaystyle \sum 
_{k=1}^{m}c_{k}\zeta^{\alpha _{k}}$, $ \zeta\in \CC ^{N}$, be a polynomial, 
$ \sigma (F)\subset \espace \sigma $, and $ 0\leq \espace \rho \leq \espace 
1$. Let further $ c_{k}=\espace \vert c_{k}\vert e^{i\theta _{k}}$, 
$ \theta _{k}\in \RR $, and denote $ \theta =\espace (\theta _{k})_{1\leq 
k\leq m}\in \RR ^{m}$.\ \par 
\espace \espace \espace For every $ \varphi \in \RR $ denote $ \overline{\varphi }{\rm =\espace 
(}\varphi {\rm ,...,}\varphi {\rm )}\in \RR ^{{\rm m}}$. Since $ {\rm A}\RR 
^{{\rm N}}{\rm =\espace }\RR ^{{\rm m}}$, there exists a vector $ \Theta 
{\rm =\espace (}\Theta _{{\rm 1}}{\rm ,...,}\Theta _{{\rm N}}{\rm )}\in 
\RR ^{{\rm N}}$ such that $ {\rm A(}\Theta {\rm )=\espace }\overline{\varphi }{\rm -}\theta 
$. Letting $ \zeta_{j}=\espace \rho e^{i\Theta _{j}}$, $ \zeta=\espace (\zeta_{j})_{j}\in 
\DD ^{N}$, we obtain\ \par 
\ \par 
  \centerline{ $ F(\zeta)=\espace \displaystyle \sum _{k=1}^{m}c_{k}\zeta^{\alpha 
_{k}}=\espace \displaystyle \sum _{k=1}^{m}\Big \vert c_{k}\Big \vert e^{i\theta 
_{k}}\rho ^{\vert \alpha _{k}  \vert }e^{i\displaystyle \sum _{j}  \alpha _{k,j}  \Theta 
_{j\espace }}=\espace \espace $}
\ \par 
  \centerline{ $ =\espace \displaystyle \sum _{k=1}^{m}\Big \vert c_{k}\Big \vert 
e^{i\theta _{k}}\rho ^{\vert \alpha _{k}  \vert }e^{i(\varphi -\theta _{k}  )}=\espace 
\Big (\displaystyle \sum _{k=1}^{m}\Big \vert c_{k}\Big \vert \rho ^{\vert 
\alpha _{k}  \vert }\Big )e^{i\varphi }=:\espace R_{\rho }e^{i\varphi }$\rm ,}
\ \par 
\rm and hence $ R_{\rho }e^{i\varphi }\in F(\DD ^{N})$\it . \rm Varying 
$ \rho $, $ 0\leq \espace \rho <\espace 1$, we get $ F(\DD ^{N})\supset \espace 
R\cdot \DD $, where $ R=\espace \Big \Vert F\Big \Vert _{W}$. The converse 
inclusion is obvious. $ \bull $\ \par 
\espace \espace (2) $ \Rightarrow $ (1). Suppose $ F$ is a polynomial 
and $ F=$ $ \displaystyle \sum _{k=1}^{m}c_{k}\zeta^{\alpha _{k}}$, 
$ c_{k}\not= \espace 0$. Since $ F$ is free, we have $ F(\overline{\DD }^{N})=$ 
$ R\cdot \overline{\DD }$, where $ R=$ $ \Big \Vert F\Big \Vert _{W}$. 
From the maximum principle (see theorem 2.1.3 in [Rud1969]) it follows 
that for every $ \lambda \in \TT $, there exists $ \zeta=\espace (e^{i\Theta 
_{j}})_{j}\in \TT ^{N}$ ($ \Theta _{j}\in \RR $) such that $ F(\zeta)=\espace 
\lambda R$. Writing $ \lambda =\espace e^{i\varphi }$, we have\ \par 
\ \par 
  \centerline{ $ \displaystyle \sum _{k=1}^{m}\Big \vert c_{k}\Big \vert =\espace 
R=\espace \overline{\lambda }\displaystyle \sum _{k=1}^{m}c_{k}\zeta^{\alpha 
_{k}}=$ $ \displaystyle \sum _{k=1}^{m}\Big \vert c_{k}\Big \vert e^{i\theta 
_{k}}e^{i(-\varphi +\espace \displaystyle \sum _{j}  \alpha _{k,j}  \Theta _{j}  )}$,}
\ \par 
\rm and so we necessarily have\ \par 
\ \par 
  \centerline{ $ e^{i(\theta _{k}  -\varphi +\displaystyle \sum _{j}  \alpha 
_{k,j}  \Theta _{j}  )}=\espace 1$ for every $ k$.}
\ \par 
\rm This means that \ \par 
  \centerline{ $ \displaystyle \sum _{j=1}^{N}\alpha _{k,j}\Theta _{j}=\espace 
\varphi \espace -\theta _{k\espace }\Big (mod\espace 2\pi \Big ),\espace \forall 
k\espace (1\leq k\leq m)$.}
\ \par 
\rm In other words, $ A(\Theta )=\espace \overline{\varphi }-\theta +\espace 
2\pi Z$, where $ Z\in \ZZ ^{m}$. Since the vector $ \theta \in \RR ^{m}$ 
is arbitrary, we obtain\ \par 
\ \par 
  \centerline{ $ \RR ^{m}=\espace \displaystyle \bigcup (A(\RR ^{N})+2\pi 
Z)$, $ the\espace union\espace over\espace all\espace Z\in \ZZ ^{m}$.}
\ \par 
\rm But this is a countable union, and so the last equality is impossible 
unless $ dim(A(\RR ^{N}))=\espace m$. The property (1) follows. $ \bull 
$\ \par 
\ \par 
\bf Corollary. \it The maximal possible size of free spectra in $ N$ 
variables is $ m=\espace N$. For a spectrum $ \sigma \subset \espace \ZZ 
_{+}^{N}$ with $ \#\sigma =\espace N$, the freedom criterion is $ detA(\sigma 
)\not= \espace 0$. $ \bull $\ \par 
\ \par 
\bf Remark. \rm Notice that in an associated matrix $ A(\sigma )$ the 
lines $ \alpha _{j}$ are always pairwise different.\ \par 
\ \par 
\bf 2.6. Examples: free circulant spectra. \rm Let $ \alpha =\espace (\alpha 
_{1,k},...,\alpha _{1,N})$ be a non-zero multiindex, $ \alpha \in \ZZ 
_{+}^{N}$, and denote $ S_{N}(x_{1},...,x_{N})=:\espace (x_{N},x_{1},...,x_{N-1})$ 
the $ N$-cyclic shift on $ \ZZ _{+}^{N}$. A \it circulant spectrum 
$ \sigma (\alpha )\espace $\rm is defined as\ \par 
\ \par 
  \centerline{ $ \sigma (\alpha )\espace =\espace \{\alpha _{k}=\espace S_{N}^{k-1}\alpha 
:\espace 1\leq k\leq N\}$.}
\ \par 
\rm Polynomials $ F$ with $ \sigma (F)\espace \subset \espace \sigma $ 
are \it homogeneous \rm of the degree $ d=\vert \alpha \vert \geq \espace 
1$:\ \par 
\ \par 
\espace \espace \espace \espace \espace \espace \espace \espace \espace \espace 
\espace $ F=\espace \displaystyle \sum _{k=1}^{N}a_{k}\zeta^{\alpha _{k}}=\espace 
\displaystyle \sum _{k=0}^{N-1}a_{k+1}\displaystyle \prod _{j=1}^{N}\zeta_{j+k}^{\alpha 
_{1,k}}$\bf ,
\ \par 
\espace \rm where $ \vert \alpha _{k}\vert =\espace \vert \alpha \vert $ 
for every $ k$, and the indexing of $ \zeta_{i}$ is $ N$-periodic.\ \par 
\ \par 
\bf Comments. \rm (1) Strictly speaking, \it in order to be a Fourier 
spectrum \rm (in particular, a subset of $ \ZZ _{+}^{N}$), the elements 
of $ \sigma (\alpha )$ should be \it pairwise different\rm , which 
gives the spectrum of the size $ \#\sigma (\alpha )=\espace N$.\ \par 
\espace \espace Notice that the equality $ S_{N}^{k}\alpha =\espace S_{N}^{j}\alpha 
,\espace k\not= j$ means that the orbit $ k\longmapsto \espace S_{N}^{k}\alpha 
$ is $ q$-periodic $ S_{N}^{q}\alpha =\espace \alpha $ with $ 1\leq q<N$, 
and $ q$ should be a divisor of $ N$. It also means that $ \alpha =$ 
$ (\alpha _{1,k},...,\alpha _{1,N})$ itself is $ q$-periodic (as usual, 
$ j\longmapsto \alpha _{1,j}$ is extended to $ \ZZ $ by $ N$-periodicity).\ \par 
\espace \espace Consequently, dealing with the circulant Fourier spectra 
$ \sigma (\alpha )$ we are formally restricted to \it non-periodic 
sequences $ \alpha $\rm . However, for speaking convenience (and slightly 
misusing the terminology), we may often disregarde this restriction 
and consider "large sense" circulant spectra.\ \par 
\ \par 
(2) \it How many circulant spectra $ \sigma $ \rm exist among all homogeneous 
spectra of the size $ N$ in $ N$ variables?\ \par 
\espace \espace \espace Given the degree $ d$, $ d\geq 1$, the number 
of multiindices $ \alpha $ having $ \vert \alpha \vert =\espace d$ 
is\ \par 
  \centerline{ $ h(N,d)=:\espace \Big (^{N-1+d}_{d}\Big )$,}
\ \par 
\rm and hence the number $ h_{c}(N,d)$ of circulant spectra (in "large 
sense") of degree $ d$ satisfies\ \par 
\ \par 
  \centerline{ $ h(N,d)/N\leq \espace h_{c}(N,d)\leq \espace h(N,d)$.}
\ \par 
\rm Indeed, $ \sigma (\alpha )=\espace \sigma (\beta )$ if and only 
if there exist $ k,l$ such that $ S_{N}^{k}\alpha =\espace S_{N}^{l}\beta 
$, and every $ \beta $ from the orbit $ \{S_{N}^{j}\alpha :\espace 0\leq 
j<N\}$ (whose length $ L$ is in the interval $ [1,N-1]$) generates 
the same spectrum).\ \par 
\espace \espace \espace On the other hand, the number of all possible 
homogeneous spectra $ \sigma =\espace \{\alpha _{1},...,\alpha _{N}\}$ 
of degree $ d$ in $ N$ variables is $ \Big (^{h}_{N}\Big )=:\espace H(N,d)$, 
where $ h=\espace h(N,d)$. Using the Stirling formula, one can see 
that, for a fixed $ d$ and $ N\longrightarrow \infty $,\ \par 
\ \par 
  \centerline{ $ h_{c}(N,d)\leq \espace h(N,d)=\espace cN^{d}(1+o_{N}(1))$, 
($ c=\espace 1/d!$),}
\rm and hence\ \par 
\ \par 
  \centerline{ $ H(N,d)=\espace {\frac{\displaystyle h!}{\displaystyle (h-N)!N!}} 
\espace =\espace (1+o_{N}(1)){\frac{\displaystyle (h/h-N)^{h-N}h^{N}}{\displaystyle 
N^{N}}} \cdot \sqrt{\displaystyle {\frac{\displaystyle h}{\displaystyle 2\pi 
(h-N)N}} }=$ }
\ \par 
\rm (since, regarding the logarithms, $ \Big (1+\espace {\frac{\displaystyle N}{\displaystyle 
h-N}} \Big )^{h-N}=\espace e^{N(1+o(1))}$ for $ d\geq 2$)\ \par 
\ \par 
  \centerline{ $ =\espace e^{N+o(N)}c^{N}N^{dN}(1+o_{N}(1))^{N}N^{-N}\cdot 
\sqrt{\displaystyle {\frac{\displaystyle 1}{\displaystyle 2\pi N}} }
=\espace $}
\ \par 
  \centerline{ $ =$ $ e^{o(N)}(ec)^{N}N^{(d-1)N}$\rm ,}
\ \par 
\rm where unessential terms are included into $ e^{o(N)}$. Finally,\ \par 
\ \par 
  \centerline{ $ {\frac{\displaystyle h_{c}(N,d)}{\displaystyle H(N,d)}} 
\leq \espace {\frac{\displaystyle (1+o_{N}(1))cN^{d}e^{-o(N)}}{\displaystyle (ce)^{N}N^{d(N-1)}}} 
=\espace $,}
\ \par 
  \centerline{ $ =\espace O\Big (M_{N}(ce)^{-N}N^{-d(N-2)}\Big )$\rm ,}
\ \par 
\rm where $ M_{N}$ can be at most subexponentially large and the principal 
term \it decreases overexponentially as $ N\longrightarrow \infty $ 
\rm for every $ d\geq \espace 2$ (even if $ ce=\espace e/d!\espace <\espace 
1$ which happens for $ d\geq 3$). For $ d=1$, $ h_{c}(N,1)=\espace 1$, 
$ H(N,1)=\espace 1\espace $. $ \bull $\ \par 
\ \par 
(3) An arbitrary polynomial $ F$ of $ deg(F)\leq \espace D$ can contain 
until $ \#\sigma (F)=\espace \sum _{d=1}^{D}h(N,d)$ monomial terms, 
whereas for a free $ F$ we have always $ \#\sigma (F)\leq \espace N$ 
(and so $ F$ is rathe\it r \rm "a fewnomial"). $ \bull $\ \par 
\ \par 
\espace \espace \espace The matrix $ A=\espace (\alpha _{k,j})_{1\leq k,j\leq 
N}$ corresponding to a circulant spectrum is \it a circulant Toeplitz 
matrix \rm (see for these matrices, for example, [Nik2020]). The set 
of its eigenvalues $ \sigma (A)=\espace \{\lambda _{k}\}$ is defined 
by the values of the \it generating polynomial $ p_{\alpha }$ \rm on 
the cyclic circle group $ G(N)$,\ \par 
\ \par 
  \centerline{ $ G(N)=\espace \{\epsilon _{N}^{k}:\espace 1\leq k\leq N\}$\bf , 
$ \epsilon _{N}=\espace e^{2\pi i/N}$}
\ \par 
\rm as follows:\ \par 
\ \par 
  \centerline{ $ \sigma (A)=\espace \Big \{\lambda _{k}=\espace p_{\alpha }(\epsilon 
_{N}^{k}):\espace 1\leq k\leq N\Big \}$,}
\ \par 
\rm where $ p_{\alpha }(z)\espace =:\espace \displaystyle \sum _{j=1}^{N}\alpha 
_{1,j}z^{j-1}$.\ \par 
\ \par 
\bf 2.6(A) Corollary. \it Given $ \alpha \in \ZZ _{+}^{N}$, the circulant 
spectrum $ \sigma (\alpha )$ is free, if and only if, $ p_{\alpha }(\epsilon 
_{N}^{k})\espace \not= \espace 0$ for every $ k$, $ 1\leq k\leq N$. 
$ \bull $\ \par 
\espace \espace \rm In particular, if $ \alpha =$ $ (\alpha _{1,k},...,\alpha 
_{1,N})$ is periodic (with a period $ q<\espace N$), $ \sigma (\alpha )$ 
is not a free spectrum (and even is not a spectrum of $ N$ elements).\ \par 
\ \par 
\bf 2.6(B) Partial case: polylinear polynomials with circulant spectra\rm . 
Let $ J\subset \espace \{1,2,...,N\}$ and\ \par 
\ \par 
  \centerline{ $ \alpha =\espace \alpha (J)=\espace (\alpha _{j})_{j=1}^{N}$ 
where $ \alpha _{j}=1\espace if\espace j\in J$, $ \alpha _{j}=\espace 0$ 
if $ j\not\in J$.}
\ \par 
\rm Consider a circulant spectrum $ \sigma (\alpha )$ where $ \alpha =\espace 
\alpha (J)$. Polynomials in $ \DD ^{N}$ having their spectra in $ \sigma 
(\alpha )$ are linear in each variable, and are of the form\ \par 
\ \par 
  \centerline{ $ F(\zeta)=\espace \displaystyle \sum _{k}a_{k}\displaystyle \prod _{j\in 
J}\zeta_{j+k}$.}
\ \par 
\espace \rm The generating polynomial is\ \par 
\ \par 
  \centerline{ $ p_{J}=:\espace p_{\alpha (J)}(z)=\espace \displaystyle \sum _{j\in 
J}z^{j-1}$.}
\ \par 
\bf (1) Periodic subsets $ J$ \rm (having periodic sequence $ \alpha (J)$) 
do not generate free spectra (matrix $ A(\sigma )$ has equal rows), 
and even do not define a spectrum of the size $ N$. In particular, 
this is the case for $ J$ being arithmetic progressions and their disjoint 
unions.\ \par 
\bf (2) A particular pattern $ J_{m}=$ $ \{1,...,m\}$, $ 1\leq m\leq N$ 
\rm defines multiindex $ \alpha =$ $ \alpha (J_{m})$ $ =$ $ (1,...,1,0,0,...)$ 
and the the spectrum $ \sigma (\alpha )$. For this case, the generating 
polynomial is\ \par 
\ \par 
  \centerline{ $ p(z)=\espace \displaystyle \sum _{j=0}^{m-1}z^{j}=\espace 
{\frac{\displaystyle 1-z^{m}}{\displaystyle 1-z}} $,}
\ \par 
\rm So, $ p(\epsilon _{N}^{k})=\espace 0\espace $for a $ k,$ $ 0<k<N$, 
if and only if $ N\vert mk$, which happens iff $ q>\espace 1$ where 
$ q=\espace GCD(N,m)$. Indeed, if $ q=\espace 1$ and $ N\vert mk$ then 
$ N\vert k$, which is impossible; conversely, if $ q>1$ then\ \par 
\ \par 
  \centerline{ $ \epsilon _{N}^{m{\frac{\displaystyle N}{\displaystyle q}} 
}=\espace \epsilon _{N}^{{\frac{\displaystyle 2\pi i}{\displaystyle N}} 
\cdot N\cdot {\frac{\displaystyle m}{\displaystyle q}} }=\espace 1$,}
\ \par 
\rm and so $ p(\epsilon _{N}^{m{\frac{\displaystyle N}{\displaystyle q}} 
})=\espace 0$. $ \bull $\ \par 
\espace \espace \bf Conclusion: \it the circulant spectrum generated 
by $ \alpha (J_{m})$ IS FREE if and only if $ GCD(N,m)=\espace 1$\rm .\ \par 
\bf (3) Yet another circulant spectrum $ \sigma (\alpha )$ \rm generated 
by the multiindex $ \alpha =$ $ (1,0,...1,0,0,...)$ (two exponents 
equal to $ 1$: $ \alpha _{1,1}=\espace 1,\espace \alpha _{1,m+1}=\espace 1$, 
$ 1\leq m<N$, all others are $ 0$).\ \par 
\espace \espace Notice that the set $ \{\epsilon _{N}^{mk}\}_{k}$ is 
a subgroup $ G(N/q)\subset \espace G(N)$ where $ q=\espace GCD(N,m)$. 
Hence the generating polynomial $ p(z)=\espace 1+\espace z^{m}$ vanishes 
at $ \epsilon _{N}^{k}$ for a $ k,\espace 0<k<N$, if and only if $ -1\in 
G(N/q)$, so that iff $ N/q$ is even.\ \par 
\espace \espace \bf Conclusion: \it the spectrum $ \sigma (\alpha )$ 
is free if and only if $ N/q$ is odd \rm (in particular, if $ q=\espace 1$ 
then $ N$ should be odd). $ \bull $\ \par 
\ \par 
\bf 2.7. Final remark: random Fourier spectra are free with high probability. 
\rm Consider $ N\times N$ random matrices\ \par 
\ \par 
  \centerline{ $ A_{N}(\xi )=\espace (\alpha _{k,j})_{1\leq k,j\leq N}$.}
\ \par 
\espace \rm with $ \alpha _{k,j}$ being independent copies of a random 
variable $\xi $ taking values $ s\in \{0,1,...,d\}$ with probabilities 
$ {\PP}(\xi =\espace s)=\espace p_{s}$, where $ 0<p_{s}<1$, $ \sum p_{s}=\espace 
1$.\ \par 
\espace \espace The problem of determining the asymptotic behaviour 
of $ {\PP}(detA_{N}(\xi )=\espace 0)$ as $ N\longrightarrow \infty $ 
is of great importance for geometric analysis, probability, graph theory, 
combinatorics, ... We cannot quote here a long list of distinguished 
results leading to the present state of the subject with all their 
very involved techniques and innovative ideas, but give only two references 
(having exhausting lists of further information), as well as mention 
several names of the contributors to this evolution: J.E.Littlewood 
and A.C.Offord (1938), J.Komlos (1967), T.Tao and V.H.Vu (2006), M.Rudelson 
and R.Vershynin (2008), J.Bourgain, V.H.Vu and P.M.Wood (2010), K.Tikhomirov 
(2020), V.Jain, A.Sah and M.Sawhney [JSS2021], A.E.Litvak and K.Tikhomirov 
[LiT2022].\ \par 
\espace \espace As a corollary of the last publication [JSS2021], it 
follows that\ \par 
\ \par 
  \centerline{ $ {\PP}(detA_{N}(\xi )=\espace 0)\espace \leq \espace cN^{2}(q+o_{N}(1))^{N}$ 
as $ N\longrightarrow \infty $, }
\ \par 
\rm where $ q=\espace \displaystyle \sum _{s}p_{s}^{2}<\espace 1$, 
and $ c>0$ is a numerical constant. In particular, for Bernoulli $ 0-1$ 
matrices with $ {\PP}(\xi =1)=\espace 1/2$, $ {\PP}(\xi =0)=\espace 1/2$ 
we have\ \par 
\ \par 
  \centerline{ $ {\PP}(detA_{N}(\xi )=$ $ 0)$ $ \leq \espace ({\frac{\displaystyle 1}{\displaystyle 
2}} +o_{N}(1))^{N}$ for $ N\longrightarrow \infty $\bf .}
\ \par 
\espace \espace \rm In the context of the present Section 2, it means 
that a RANDOM FOURIER SPECTRUM $ A_{N}(\xi )=$ $ (\alpha _{k,j})_{1\leq 
k,j\leq N}$ of the size $ N$ and in $ N$ variables having a limited 
degree $ d\geq \espace max_{k,j}\alpha _{k,j}$ IS FREE with a probability 
$ {\PP}=\espace 1-\espace {\PP}(detA_{N}(\xi )=\espace 0)$ which is 
(at least) exponentially close to $ 1$ as $ N\longrightarrow \infty $. 
For uniformly distributed Fourier spectra of polylinear polynomials, 
the decay of $ {\PP}(detA_{N}(\xi )=$ $ 0)$ is $ ({\frac{1}{2}} )^{N}\cdot 
M_{N}$ with a subexponential $ M_{N}$.\ \par 
\espace \espace It is also worth menitioning that article [JSS2021] 
claims that probabilities $ {\PP}(detA_{N}(\xi )=$ $ 0)$ and $ {\PP}(A_{N}(\xi 
)\espace has\espace two\espace equal\espace rows)$ have the same rate 
of decreasing, and so for the random Fourier spectrum of the size $ 
N$ (where all rows are different), the probability $ {\PP}(detA_{N}(\xi 
)=$ $ 0)$ can be even smaller.\ \par 

{\bf AI Statement.} AI tools were used solely for proofreading, including the correction of typographical, spelling, and grammatical errors. All mathematical results and proofs were developed by the author, who takes full responsibility for the content of the manuscript.
\ \par 
\ \par 
  \centerline{ \bf References}
\ \par 
\espace \espace \rm [AbN] E. Abakumov and N. Nikolski, \it Cyclic functions in polydiscs and balls via free polynomials and Fourier spectral smoothness \rm preprint, submitted to arXiv, 2026. \par 
\espace \espace [Ahi1947] N.I. Ahiezer, \it Commentaries to "\rm P.Chebyshev, 
\it Sur l'interpolation dans le cas d'un grand nombre de donn\'ees\rm , 
M\'emoires de l'Acad\'emie de St.Petersbourg, VII S\'erie, vol I, 1859\it ", 
\rm reproduced in: \it "P.L.Chebyshev Oeuvres compl\`etes"\rm , vol 
1, SPb, 1899, pp. 387-495\it ", - (\rm (Russian) \it pp. 507-514 \rm in 
: \it "Polnoe sobranie sochinenii P.L.Chebysheva", tom II\rm , AN URSS, 
Moskva-Leningrad, 1947\it .\ \par 
\espace \espace \rm [Ahi1947b] N.I. Ahiezer, \it Lectures on the theory 
of approximation\rm , OGIZ, Moscow-Leningrad, 1947 (Russian), 323 pp 
(MR0025598); Engl. transl. N.I.Achiezer, \it Theory of approximation\rm , 
Dover Publications, 1992, 307pp.\ \par 
\espace \espace [Bae2003] L. B\'aez-Duarte, \it A strengthening of 
the Nyman-Beurling criterion for the Riemann hypothesis\rm , Atti Acad. 
Naz. Lincei 14 (2003), 5-11.\ \par 
\espace \espace [Bae2005] L. B\'aez-Duarte, \it A general strong Nyman-Beurling 
criterion for the Riemann Hypothesis\rm , Publ. Inst. Math. Nouvelle 
s\'erie (Beograd), 78(92), 2005, 117-125.\ \par 
\espace \espace [Bal2002] M. Balazard, \it Completeness problems and 
the Riemann Hypothesis: an annotated bibliography\rm , pp.21-47 in 
"Surveys in Number Theory", A.K.Peters/CRC Press, 2002.\ \par 
\espace \espace [Ber2018] L. Bergqvist, \it A note on cyclic polynomials 
in polydiscs\rm , Anal. Math. Phys. (2018), 8: 197-211.\ \par 
\espace \espace [BeW2014] I. Berkes and M. Weber, \it On series of 
dilated functions\rm , The Quarterly J. Math. 65:1 (2014), 25-52.\ \par 
\espace \espace [Beu1945] A. Beurling, \sl On the completeness of $ 
\{\psi (nt)\}$ on $ L^{2}(0,1)$\rm , a seminar talk 1945, \it The collected 
Works of Arne Beurling, Vol.2: Harmonic Analysis\rm , Contemp. Mathematicians, 
Birkha\"user, Boston, 1989, 378-380.\ \par 
\espace \espace [Beu1949] A. Beurling, \it On two problems concerning 
linear transformations in Hilbert space\rm , Acta Math., 81 (1949), 
239-255.\ \par 
\espace \espace [Boh1913] H. Bohr, \sl \"Uber die Bedeutung der Potenzreihen 
unendlich vieler Variabeln in der Theorie der Dirichletschen Reien 
$ \sum {\frac{a_{n}}{n^{s}}} $\rm , Nachr. Ges. Wiss. G\"ottingen. 
Math.-Phys. Kl., 1913, A9, 441-488.\ \par 
\espace \espace [BoH1997] A. Borichev and H. Hedenmalm, \it Harmonic 
functions of maximal growth: invertibility and cyclicity in Bergman 
spaces\rm , J. Amer. Math. Soc. 10 (1997), 761-796.\ \par 
\espace \espace [Bou1946] D.G. Bourgin, \it A class of sequences of 
functions\rm , Trans. Amer. Math. Soc., 60:3 (1946), pp. 478-518.\ \par 
\espace [Che1859] P. Chebyshev, \it Sur l'interpolation dans le cas 
d'un grand nombre de donn\'ees\rm , M\'emoires de l'Acad\'emie de St.Petersbourg, 
VII S\'erie, vol I, 1859 (Russian transl. in: "P.L.Chebyshev Oeuvres 
compl\`etes", vol 1, SPb, 1899, pp. 387-495; Reproduced in: "Polnoe 
sobranie sochinenii P.L.Chebysheva", tom II, pp.244-314, AN URSS, Moskva-Leningrad, 
1947)\ \par 
\espace \espace [DGu2021] H. Dan and K. Guo, \it The periodic dilation 
completeness problem: cyclic vectors in the Hardy space over the infinite-dimensional 
polydisc\rm , J. London Math. Soc., 103:1 (2021), 1-34.\ \par 
\espace \espace [DGu2026] H. Dan and K. Guo, \it The Kozlov completeness 
problem\rm , arXiv:2005.09779v5, 15 Jun 2026, 75pp.\ \par 
\espace \espace [DGN2021] H. Dan, K. Guo, J. Ni, \it Invariant subspaces 
of the Bergman spaces in infinitely many variables\rm , arXiv:2103.04145v2, 
2021.\ \par 
\espace \espace [EKMR2014] O. El-Fallah, K. Kellay, J. Mashreghi, Th. 
Ransford, \it A primer on the Dirichlet spaces\rm , Cambridge Univ. 
Press, Cambridge 2014.\ \par 
\espace \espace [Gar1981] J.B. Garnett, \it Bounded analytic functions, 
\rm AP, 1981.\ \par 
\espace \espace [Gel1997] R. Gelca, \it Topological Hilbert Nullstellensatz 
for Bergman spaces\rm , Integral Eq. Oper. Theory, 28:2 (1997), 191-195.\ \par 
\espace \espace [GN1968] R. Gosselin and J. Neuwirth, \it On Paley-Wiener 
bases\rm , J. Math. Mech. 18 (1968/1969), 871-879.\ \par 
\espace \espace [Har1947] Ph. Hartman, \it Multiplicative sequences 
and T\"oplerian $ (L^{2})$-bases\rm , Duke Math. J., 14 (1947), 755-767.\ \par 
\espace \espace [HarW1948] Ph.Hartman and A. Wintner, \it T\"oplerian 
$ (L^{2})$-bases\rm , Trans. Amer. Math. Soc., 63 (1948), 207-225.\ \par 
\espace \espace [HaS2025] M. Hartz and J. Sampat, \it Shift-cyclicity 
in analytic function spaces\rm , arXiv:2409.10224v3 [math.FA], pp. 
1-45, 2025.\ \par 
\espace \espace [HaSh2025] M. Hartz and O. Shalit, \it Operator theory 
and function theory in Drury-Arveson space and its quotients\rm , arXiv: 
1308.1081v7 [math.FA] 3 Feb 2025, 61 pp.\ \par 
\espace \espace [HLS1997] H. Hedenmalm, P. Lindquist, and K. Seip, 
\sl A Hilbert space of Dirichlet series and systems of dilated functions 
in $ L^{2}(0,1)$\rm , Duke Math. J., 86 (1997), 1-37.\ \par 
\espace \espace [HLS1999] H. Hedenmalm, P. Lindquist, and K. Seip, 
\sl Addendum to "A Hilbert space of Dirichlet series and systems of 
dilated functions in $ L^{2}(0,1)$"\rm , Duke Math. J., 99 (1999), 
175-178.\ \par 
\espace \espace [JSS2021] V. Jain, A. Sah, M. Sawhney, \it Singularity 
of discrete random matrices\rm , Geom. Funct. Anal. 31:5 (2021), 1160-1218.\ \par 
\espace \espace [KKRS2019] G. Knese, L. Kosinski, T. Ransford, A. Sola, 
\it Cyclic polynomials in anisotropic Dirichlet spaces\rm , J.Anal.Math., 
138:1 (2019), 23-47.\ \par 
\espace \espace [KoV2022] L. Kosinski, D. Vavitsas, \it Cyclic polynomials 
in Dirichlet-type spaces in the unit ball of $ {\Bbb C}^{2}$\rm , arXiv: 
2212.12013v1, 19pp, 2022.\ \par 
\espace \espace [Koz1948a] V.Ya. Kozlov, \sl On the completeness of 
systems of functions $ \{\varphi (nx)\}$ in the space $ L^{2}(0,2\pi )$ 
\rm (Russian), Doklady Akad. Nauk SSSR, 61 (1948), 977-980.\ \par 
\espace \espace [Koz1948b] V.Ya. Kozlov, \sl On the completeness of 
the system of functions $ \{\varphi (nx)\}$ in the space of odd functions 
from $ L^{2}(0,2\pi )$ \rm (Russian), Doklady Akad. Nauk SSSR, 62 (1948), 
13-16.\ \par 
\espace \espace [Koz1950] V.Ya. Kozlov, \sl On the completeness of 
a system of functions of type $ \{\varphi (nx)\}$ in the space $ L^{2}$ 
\rm (Russian), Doklady Akad. Nauk SSSR, 73 (1950), 441-444.\ \par 
\espace \espace [LiT2022] A.E. Litvak, K. Tikhomirov, \it Singularity 
of sparse Bernoulli matrices\rm , Duke Math. J. 171:5 (2022), 1135-1233.\ \par 
\espace \espace [Mar1898] A.A. Markov, \it Sur les valeurs limites 
des int\'egrales li\'ees \`a l'interpolation \rm (Russian: \it "O predel'nyh 
velichinah integralov v sviazi s interpolirovaniem"\rm ), M\'emoires 
de l'Acad\'elie Imp\'eriale des Sciences (Zapiski Akademii Nauk), Saint 
Petersbourg, t.VI n$\circ $5, 69pp. (Reproduced in: \it Selected works 
\rm (Izbrannye trudy), OGIZ, Moskva-Leningrad, 1948, pp.146-230)\ \par 
\espace \espace [Mit2017] B. Mityagin, \it Systems of dilated functions: 
completeness, minimality, basisness\rm , Funct. Anal. Appl., 51:3 (2017), 
236-239; see also arXiv:1612.06791v (20 Dec 2016).\ \par 
\espace [Mun1922] H. M\"untz, \it Beziehengen der Riemannschenzerta-Funktion 
zu willk\"urlichen reellen Funktionen, \rm Mat. Tidskr. B. Aargang 
1922 (1922), 39-47.\ \par 
\espace \espace [NGN1970] J. Neuwirth, J. Ginsberg, and D. Newman, 
\sl Approximation by $ f(kx)$\rm , J. Funct. Anal., 5 (1970), 194-203.\ \par 
\espace \espace [Nie2013] M. Nielsen, \it Summation of multiple Fourier 
series in matrix weighted $ L_{p}$\rm , J. of Math., 2013, Wiley online 
library, https://doi.org/10.1155/2013/135245.\ \par 
\espace \espace [Nik1974] N. Nikolski, \it Selected problems of weighted 
approximation and spectral analysis\sl , \rm Trudy Math. Inst. Steklova, 
vol. 120 (1974) Moscow (Russian); English transl.: Proc. Steklov Math. 
Inst., No 120, AMS, Providence, 1976.\ \par 
\espace \espace \espace [Nik1978] N. Nikolski, \sl Two problems on 
the spectral synthesis\rm , Zapiski Nauchn. Seminarov LOMI, 81, 139-141 
(1978); reprinted in: J. Soviet Math. 26 (1984), 2185-2186; and also 
reprinted in Lect. Notes Math., Springer\tt -\rm Verlag, vol.1043 (1984), 
378\tt -\rm 381.\ \par 
\espace \espace [Nik1986] N. Nikolski, \it Treatise on the shift operator\rm , 
Springer\tt -\rm Verlag, Berlin etc., 1986 (Russian original: \it Lekzii 
ob operatore sdviga\rm , "Nauka", Moskva, 1980)\ \par 
\espace \espace [Nik2012] N. Nikolski, \it In a shadow of the RH: Cyclic 
vectors of Hardy spaces on the Hilbert multidisc, \rm Ann. Inst. Fourier\it , 
62:5 (2012), 1601-1626.\ \par 
\espace \rm [Nik2017] N. Nikolski, \it Binomials whose dilations generate 
$ H^{2}({\Bbb D})$\rm , Algebra and Analysis (St.Petersburg), 29:6 
(2017), 159-177.\ \par 
\espace \espace [Nik2018] N. Nikolski, \it Addendum and Corrigendum 
to the paper "In a shadow of the RH: cyclic vectors of Hardy spaces 
on the Hilbert multidisc, Ann. Inst. Fourier\rm , \it 62:5 (2012), 
1601-1626"\rm , Ann. Inst. Fourier (Grenoble), 68:2 (2018), 563-567.\ \par 
\espace \espace [Nik2018b] N. Nikolski, \it Kozlov's completeness problem. 
The current state of the dilation completeness problem\rm , A PPT talk 
in the MSU analysis seminar 2018, and in the KCL (London) analysis 
seminar 2017 \it (\rm https://math.msu.edu/seminars/Talk View.aspx?talk=15389 
(2018)).\ \par 
\espace \espace [Nik2019] N. Nikolski, \it Hardy Spaces\rm , Cambridge 
Univ. Press, 2019 (French edition: El\'ements d'analyse avanc\'ee. 
Espaces de Hardy, Belin Editors Paris, 2012).\ \par 
\espace \espace [Nik2020] N. Nikolski, \it Toeplitz matrices and operators\rm , 
Cambridge Studies in Adv. Mathematics, 182, Cambridge, 2020 (French 
edition: \it Matrices et op\'erateurs de Toeplitz\rm , Calvage et Mounet 
Editors, Paris, 417 pp, 2017).\ \par 
\espace \espace [Nik2023] N. Nikolski, \it On the cyclicity of dilated 
systems in lattices: multiplicative sequences, polynomials, Dirichlet-type 
spaces and algebras\rm , Moroccan J. Pure and Appl. Analysis (MJPAA), 
9(2), 238-275 (2023); see also arXiv:2511.18188v1 [mathFA], 2025.\ \par 
\espace \espace [NKh1988] N. Nikolski and V. Khavin, \it Results of 
V.I.Smirnov in complex analysis and their subsequent developments\rm , 
pp. 111-145 in: \it "V.I.Smirnov, Izbrannye Trudy [Selected Works] 
Complex Analysis. Mathematical diffraction theory". \rm (With a biography 
of Smirnov by O.A.Ladyzhenskaya; compiled and with supplementary material 
by V.M.Babich, N.K.Nikolski and V.P.Khavin), Leningrad University, 
Leningrad 1988, 280 pp., ISBN: 5-288-00286-X (MR 1064111; Zbl 0699.01037).\ \par 
\espace \espace [Nym1950] B. Nyman, \sl On the one\tt -\sl dimensional 
translation group and semi \tt -\sl group in certain function spaces, 
\rm Thesis, Uppsala Univ., 1950.\ \par 
\espace \espace [PSz1925] G. Polya and G. Szeg\"o, \it Problems and 
theorems in Analysis\rm , Vol. I\&II, Springer, 1976 (for 3rd English 
edition); for original German edition "\it Aufgaben und Lehrs\"atze 
aus der Analysis"\rm , Band I\&II, Springer, Berlin, 1925).\ \par 
\espace \espace [Que2015] H. Queff\'elec, \it Espaces de s\'eries de 
Dirichlet et leurs op\'erateurs de composition\rm , Annales math. Blaise 
Pascal, 22 N{\char'27}S2 (2015), 267-314.\ \par 
\espace \espace [RiS2016] S. Richter, J.Sunkes, \it Hankel operators, 
invariant subspaces, and cyclic vectors in the Drury-Arveson space\rm , 
Proc. Amer. Math. Soc., 144:6 (2016), 2575-2586.\ \par 
\espace \espace [Riv1990] Th. Rivlin, \it Chebyshev polynomials: from 
approximation theory to algebra and number theory\rm , 2nd edition, 
1990, Wiley Eds.\ \par 
\espace \espace [Rom1946] N.P. Romanov, \it Hilbert space and the theory 
of numbers\rm , Izvestia Acad. Nauk SSSR, 10:1 (1946), 3-34 (Russian); 
MR0016390.\ \par 
\espace \espace [Rom1951] N.P. Romanov, \it Hilbert space and the theory 
of numbers. II\rm , Izvestia Acad. Nauk SSSR, Ser. Mat. 15:2 (1951), 
131-152 (Russian).\ \par 
\espace \espace [Rud1969] W. Rudin, \it Function theory in polydiscs\rm , 
W.A.Benjamin, Inc, N.Y.-Amsterdam, 1969.\ \par 
\espace \espace [Rud1980] W. Rudin, \it Function theory in the unit 
ball of $ {\Bbb C}^{n}$, \rm Springer-Verlag, Berlin-N.Y., 1980.\ \par 
\espace \espace [Shi1974] A. Shields, \sl Weighted shift operators 
and analytic function theory\rm , pp. 49-128 in: \it Topics in operator 
theory\rm , ed. C.Pearcy, Math. Surveys No 13, Amer. Math. Soc., 1974, 
Providence.\ \par 
\espace \espace [Smi1928] V.I. Smirnov (V.Smirnoff), \it Sur la th\'eorie 
des polynomes orthogonaux \`a une variable complexe, \rm J. of the 
Phys.-Mathem. Society Leningrad, vol.II Fasc.1 (1928), 155-179.\ \par 
\espace [Smi1932] V.I. Smirnov (V.Smirnoff), \it Sur les formules de 
Cauchy et de Green et quelques probl\`emes qui s'y rattachent, \rm Izvestia 
Acad. Nauk SSSR, series phys.-mathem., 3 (1932), 338-372 (Zbl 0005.10702).\ \par 
\espace [Sze1920/1921] G. Szeg\"o, \it Beitrage zur Theorie der Toeplizschen 
Formen, I und II\rm , Math. Zeitschr., Bd 6 Heft 3/4 (1920), p. 176; 
Bd 9 Heft 3/4 (1921), p.175.\ \par 
\espace \espace [Tit1951] E.C. Titchmarsh, \it The theory of the Riemann 
Zeta-function\rm , Oxford Science Publications, 1951.\ \par 
\espace \espace [TrV1997] S. Treil and A. Volberg, \it Wavelets and 
the angle between past and future, \rm J. Funct. Anal., 143:2 (1997), 
269-308.\ \par 
\espace \espace [Vas1995] V. Vasyunin, \it On a biorthogonal system 
associated with the Riemann Hypothesis\rm , Algebra i Analiz 7 (1995), 
118-135 (Russian); English Transl.: St.Petersburg Math. J., 7 (1996), 
405-419.\ \par 
\espace \espace \espace [Win1944] A. Wintner, \it Diophantine approximation 
and Hilbert's space\rm , Amer. J. Math., 66 (1944), 564-578.\ \par 
\espace \espace \espace [Zhu2005] K. Zhu, \it Spaces of holomorphic 
functions in the unit ball\rm , Springer, N.Y., 2005.\ \par 
\ \par 
\espace \espace Universit\'e de Bordeaux\ \par 
\espace \espace Institut de Math\'ematiques\ \par 
\espace \espace 351 cours de la Lib\'eration, Talence 33405, France\ \par 
\espace \espace nikolski@math.u-bordeaux.fr\ \par 
\ \par 

\end{document}